\documentclass[11pt]{amsart}

\usepackage[T1]{fontenc}
\usepackage{lmodern}
\usepackage{amsmath,amsthm,amscd,amssymb,mathrsfs,booktabs,array,microtype}
\usepackage{url}
\usepackage{verbatim}
\usepackage{graphicx}
\usepackage{hyperref}
\usepackage{tikz-cd}

\hypersetup{colorlinks=true}

\numberwithin{equation}{section}
\newtheorem{Thm}{Theorem}[section]
\newtheorem{Prop}[Thm]{Proposition}
\newtheorem{Lem}[Thm]{Lemma}
\newtheorem{Cor}[Thm]{Corollary}

\newtheorem{Remark}[Thm]{Remark}

\DeclareMathOperator{\Hom}{Hom}
\DeclareMathOperator{\End}{End}
\DeclareMathOperator{\Aut}{Aut}
\DeclareMathOperator{\Ext}{Ext}
\DeclareMathOperator{\Ind}{Ind}

\DeclareMathOperator{\Z}{\mathbb{Z}}
\DeclareMathOperator{\Q}{\mathbb{Q}}
\DeclareMathOperator{\F}{\mathbb{F}}
\DeclareMathOperator{\GL}{\operatorname{GL}}
\DeclareMathOperator{\tr}{\operatorname{tr}}
\DeclareMathOperator{\soc}{\operatorname{soc}}

\DeclareMathOperator{\cyclic}{\hat{\mathcal{A}}_{n-1}^{(1)}}

\newcommand{\Rep}[1]{Rep^{nil}({#1})}
\newcommand{\ovr}[1]{\overrightarrow{#1}}
\newcommand{\fock}[1]{|{#1}\rangle}

\title[dual canonical basis and inverse Kazhdan-Lusztig polynomials]{$\cyclic$ Dual canonical basis and inverse Kazhdan-Lusztig polynomials of completely periodic type}
\author{Renda Ma}
\address{
 Department of Mathematics\\ School of Science\\ Heilongjiang University of Science and Technology \\
 Harbin, Heilongjiang, China}
 \email{marenda1@usth.edu.cn}
\begin{document}
\maketitle

\begin{abstract}
    We give three proofs of Conjecture~19 in Hubery's paper \cite{Hubery2}. This result provide a formula for dual canonical basis of completely periodic type for $\cyclic$ quivers. Using this result, we show some calculations of inverse $\cyclic$ Kazhdan-Lusztig polynomials of completely periodic type.
\end{abstract}

\section{Introduction}

Let $\cyclic$ be the cyclic quiver with vertex set $\Z/n\Z$ and arrows $i\to i-1$. The category of nilpotent representations of $\cyclic$ over finite field $\mathbb F_q$, denoted by $\Rep{\cyclic}$, is uniserial and hereditary. Simple representations in $\Rep{\cyclic}$ are denoted by $S_i, i\in \Z/n\Z$; indecomposable representations in $\Rep{\cyclic}$ are denoted by $I_{[i;l]}$ where $i\in \Z/n\Z, l\ge 1$. 

The Ringel-Hall algebra is an associative algebra whose multiplication counts short exact sequences with prescribed isomorphism classes in a module category. In particular, Ringel has shown that for the category of quiver representations, the Ringel-Hall algebra is related to a Kac-Moody algebra \cite{Ringel}. Lusztig used this idea to construct geometric canonical bases of quantum groups using perverse sheaves on quiver representation varieties \cite{Lusztig1}. For our purposes, let $H_n$ be the generic Hall algebra of nilpotent representations of the cyclic quiver with $n$ vertices. Write
$Z_n$ for its center, $b_X$ for a canonical basis element, and $b_X^\ast$ for the corresponding dual basis element with respect to Green's pairing. For the Jordan quiver, i.e. $n=1$, Lusztig showed which elements correspond to Schur polynomials \cite{Lusztig2}. Schiffmann subsequently investigated $H_n$ for general $n$ and showed $H_n=U_q(\widehat{sl_n})^+\otimes Z_n$ \cite{Schiffmann1}, \cite{Schiffmann2} and $Z_n = \bigoplus_\lambda \Q[q,q^{-1}]b_{\ovr{\lambda}}^*$, where $b_{\ovr{\lambda}}^*$ are dual canonical basis of completely periodic type. Continuing this work, Hubery provided another basis $\{x_\lambda\}$ for $Z_n$ in \cite{Hubery1} and made the following conjecture in \cite{Hubery2} 
\[ 
b_{\ovr{\lambda}}^\ast = \Phi_n(S_\lambda(t)),\text{ and } \operatorname{pr_{Z_n}}(b_{\ovr{\lambda}}) = \Phi_n(s_\lambda). 
\] 
The two parts of the conjecture are dual to each other. We will prove the second equality; the first then follows by duality. Hubery's conjecture is a generalization of Lusztig's result from Jordan quiver representations to cyclic quiver representations.  

The paper is organized as follows. Section \ref{preliminaries} contains preliminary material on quiver representations, Hall algebra and canonical bases. The main references are \cite{Schiffmann3},\cite{Schiffmann4},\cite{Lusztig1}. In Section \ref{onerowcase}, we provide a proof for the case $\ovr{(r)} = \{(r),\dots,(r)\}$. This proof was developed independently by the author. For general $\ovr{\lambda}$, we will provide 3 proofs, each using different techniques. Section 4 to Section 7 is the first proof based on geometry and Fourier transform. Section 8 we discuss some calculations on inverse affine Kazhdan-Lusztig polynomials. Section 9 is a proof of conjecture 19 using algebraic method. Section 10 is a proof of conjecture 19 by Fock space. 

\section*{Acknowledgements}

In this paper, parts of the proof were provided by OpenAI GPT-6.1-sol, the author has verified the proof and is responsible for this paper. The author would like to thank their parents for their support, and also Mr. Yushuai Chen for his encouragement.

\section{Preliminaries}\label{preliminaries}

\subsection{Quiver representations}

\subsubsection{Quiver representation $Rep(\mathcal Q)$}
Let $\mathcal Q=(\mathcal Q_0,\mathcal Q_1)$ be a quiver with vertex set $\mathcal Q_0$, arrow set $\mathcal Q_1$. A quiver representation $(V,f)$ over a field $\mathbb F$ of $\mathcal Q$ assigns a vector space $V_i$ over $\mathbb F$ to each vertex, i.e. $V=\oplus_{i\in Q_0} V_i$ and assigns to each arrow with head at vertex $i$, tail at vertex $j$, a map $f_{ji}: V_j\rightarrow V_i$. For any $V\in Rep(\mathcal Q)$, we call $\mathbf{d}=\bigoplus_i \dim{V_i}$ the dimension of the representation. Let's use $Rep{\mathcal Q}$ denote the category of representations of $\mathcal Q$. A representation is called nilpotent if $f_{i_ki_{k-1}}f_{i_{k-1}i_{k-2}}\dots f_{i_{k-l}i_{k-l-1}}=0$ for $l\gg 0$, any $i_k\in \mathcal Q_0$. Let $M,N$ be two representations in $Rep{\mathcal Q}$, then a morphism $\phi:M\rightarrow N$ is a family of maps $\phi_i:M_i\rightarrow N_i,\,,\forall i\in \mathcal Q_0$ such that the following diagram commutes:
\[
   \begin{tikzcd}
     M_i \arrow[r,"f_{i\,i-1}"] \arrow[d,"\phi_i"] & M_{i-1} \arrow[d, "\phi_{i-1}"] \\
     N_i \arrow[r,"g_{i\,i-1}"] & N_{i-1}
   \end{tikzcd}
\]
for all $i\in \mathcal Q_0$. $M$ and $N$ are isomorphic to each other if there is an isomorphism between them. 

Fix a dimension vector $\mathbf d=(d_i)$. All representations of quiver $\mathcal Q$ with fixed dimension $\mathbf{d}$ is denoted as $Rep_\mathbf{d}(\mathcal Q)$. Clearly $Rep_\mathbf{d}(\mathcal Q) \cong \bigoplus_i\Hom(\mathbb F_q^{d_i},\mathbb F_q^{d_{i-1}})$. Let $GL_\mathbf{d}$ denote $\prod_iGL_{d_i}$. There is an action of $GL_\mathbf{d}$ on $Rep_{\mathbf{d}}{\mathcal Q}$ by conjugation. Denote an orbit of $M\in Rep_\mathbf{d}(\mathcal Q)$ as $O_M$. Clearly, isomorphic objects in $Rep_\mathbf{d}(\mathcal Q)$ are in the same orbit. 

\begin{Lem}[Orbit dimension]\label{lem:orbitdim}
$\dim O_M=\dim GL_{\mathbf d}-\dim\End(M)$.
\end{Lem}

\begin{proof}
The orbit of $M$ is $GL_{\mathbf d}/\operatorname{Stab}(M)$ with
$\operatorname{Stab}(M)=\Aut(M)$, an open dense subset of the vector space $\End(M)$;
so $\dim O_M=\dim GL_{\mathbf d}-\dim\End(M)$.
\end{proof}

\subsubsection{Nilpotent cyclic quiver representations}

Let $\mathbb F_q$ be the finite field wjith $q$ elements. In this paper, we mainly consider category of nilpotent representations of $\cyclic$ over $\mathbb F_q$, denoted as $\Rep{\cyclic}$. Simple objects of $\Rep{\cyclic}$ are denoted as $S_i$, they are just representations with a one-dimensional vector space at vertex $i$ and zero dimension everywhere else. Indecomposable representations of $\Rep{\cyclic}$ are classified by multipartitions. For $i\in\Z/n\Z$ and $l\ge 1$, the \emph{interval module} $I_{[i;l]}$ is indecomposable nilpotent
representations of $\cyclic$ with basis $\{e_v : v=i+l-1,\dots,i\}$ (indices read as integers, so $e_v$ and $e_{v+n}$ are distinct vectors at the same vertex), where $e_v$ lies in vertex $v\bmod n$, arrows send $e_v$ to $e_{v-1}$ and kill the socle vector. Its socle is $S_i$ (the vector $e_i$), its top is $S_{i+l-1}$ (the vector $e_{i+l-1}$), and $\dim I_{[i;l]}$
has entry $\#\{v\in[i,i+l-1]:v\equiv j\pmod n\}$ at vertex $j$. By convention $I_{[i;0]}=0$. For a multipartition $\boldsymbol\lambda=(\lambda^{(i)})_{i\in I}$, $I_{\boldsymbol\lambda} = \bigoplus_iI_{[i;\lambda^{(i)}]}$.

\begin{Lem}[Hom formula] \label{lem:hom}
For two interval modules, $I_{[i;L]}$ and $I_{[j;l]}$
\begin{equation*}
\dim\Hom\big(I_{[i;L]},\,I_{[j;l]}\big)
=\#\big\{\,t\in[0,\min(L,l)-1]: \ j+t\equiv i+L-1\pmod n\big\}.
\end{equation*}
\end{Lem}

\begin{proof}
A map $\phi:I_{[i;L]}\to I_{[j;l]}$ is determined by the image
$x=\phi(e_{i+L-1})\in I_{[j;l]}$ of the generator $e_{i+L-1}\in I_{[i;L]}$, which
lies at the top vertex $i+L-1$. $x$ must lie in the same vertex as $e_{i+L-1}$. Choosing a chain basis $\omega_j,\dots,\omega_{j+l-1}$ of $I_{[j;l]}$, writing $x=\sum_{v}c_v \omega_v$ over
the target basis $\{\omega_v:v=j,\dots,j+l-1\}$ (with $\omega_v$ at vertex $v\bmod n$). Then since $x$ lies in vertex $i+L-1$, so $ v \equiv i+L-1 \pmod n$.  The basis $e_{i+L-1}$ is eliminated by $L$ successive arrow maps, written this relation as $\gamma^{L}e_{i+L-1}=0$, then 
\[
  \phi(\gamma^Le_{i+L-1})=\gamma^{L}x=0
\]
so 
\[
  \gamma^L(\sum_v c_v\omega_v)=\sum_vc_v\gamma^L(\omega_v)=0
\]
Since 
\[
  \gamma^L \omega_v=
    \begin{cases}
      \omega_{v-L}, \quad & v-L\ge j\\
      0, \quad & \text{otherwise}
    \end{cases}
\]
this forces $c_v=0$ for $v\ge j+L$. Also originally $j\le v\le j+l-1$. The surviving $v$ are those in
$[j,j+\min(l,L)-1]$ with $v\equiv i+L-1\pmod n$; writing $v=j+t$ gives the claimed count.
\end{proof}

For a general module $M=\bigoplus_k I_{[i_k;L_{i_k}]}$, additivity gives
$\dim\Hom(M,N)=\sum_{i_k}\dim\Hom(I_{[i_k;L_{i_k}]},N)$. In the special case
$M=\bigoplus_{i=0}^{n-1} I_{[i;m_i]}$ ($m_i\ge 0$), by lemma \ref{lem:hom}
\begin{equation}\label{eq:homM}
\dim\operatorname{Hom}(M, I_{[j;l]})
=\sum_{i=0}^{n-1}\#\{t\in[0,\min(m_i,l)-1]: j+t\equiv i+m_i-1\pmod n\}.
\end{equation}
Substitute $u=m_i-1-t$, so $t=m_i-1-u$ and $u\in[\max(0,m_i-l),m_i-1]$; then
$j+t\equiv i+m_i-1$ becomes $i\equiv j-u\pmod n$. For each $u\ge 0$ the congruence
$i\equiv j-u$ has a unique solution $i\in\{0,\dots,n-1\}$, so \eqref{eq:homM} collapses to
\begin{equation}\label{eq:hom2}
\dim\operatorname{Hom}(M,I_{[j;l]})
=\#\big\{u\ge 0\ :\ 1\le m_{j-u}-u\le l\big\}.
\end{equation}

In particular, for $M_r=\bigoplus_i I_{[i;r]}$, i.e. $m_i=r, \, \forall i\in \mathcal Q_0$
\begin{equation}
\label{eq:homdiag}
\dim\Hom\big(M_r,\,I_{[j;l]}\big)=\min(r,l),\qquad
\dim\End\big(I_{[a;L]}\big)=\Big\lceil\frac{L}{n}\Big\rceil,
\end{equation}
and, for full-cycle interval modules,
\begin{equation}
\label{eq:homfull}
\dim\Hom\big(I_{[a;nm]},\,I_{[b;nm']}\big)=\min(m,m').
\end{equation}

\subsection{Hall algebra}

We use the conventions of \cite[Sections 3 and 5]{Hubery2}; see also
\cite[Lecture 1]{Schiffmann3}. Put 
$\delta=(1,\dots,1)\in \mathbb N^n$. For a representation $M$, write
$\dim M=\mathbf d=(d_i)_{i\in I}$ for its dimension vector and
$|\mathbf d|=\sum_i d_i$ for its total dimension. We also set
$g(\mathbf d)=\sum_i d_i^2$ and $h(M)=\dim\End(M)$.
Throughout, $v$ is an indeterminate and $|\mathbb F_q|=q=v^2$; finite-field counting
formulas are obtained by specializing $q$ to a prime power.

\subsubsection{Hall numbers and multiplication.}
The isomorphism classes of nilpotent cyclic-quiver representations are
independent of the ground field, by their decomposition into interval
modules. For representatives $M,N,X$ over $\F_q$, the Hall number is
\[
 F_{MN}^{X}(q)=\#\{U\subseteq X:U\cong N,\ X/U\cong M\}.
\]
Here $U$ is a subrepresentation. Thus the second index specifies the
submodule and the first specifies the quotient. These numbers are
values of polynomials $F_{MN}^{X}(q)\in\Z[q]$
\cite[Theorem 16]{Hubery2}.

For our arrow convention $i\to i-1$, the Euler form is
\begin{equation}\label{eq:hall-euler-prelim}
 \langle\mathbf a,\mathbf b\rangle
 =\sum_{i\in I}a_i b_i-\sum_{i\in I}a_i b_{i-1}.
\end{equation}
If $\dim M=\mathbf a$ and $\dim N=\mathbf b$, it equals
$\dim\Hom(M,N)-\dim\Ext^1(M,N)$. The generic Hall algebra $H_n$ is the
$\Q(v)$-vector space with basis $\{u_M\}$, indexed by isomorphism
classes, and multiplication
\begin{equation}\label{eq:hall-product-prelim}
 u_Mu_N=v^{\langle\dim M,\dim N\rangle}
          \sum_X F_{MN}^{X}(v^2)u_X.
\end{equation}
It is associative, has unit $u_0$, and is graded by dimension vectors.
We use this positive Hall algebra, without adjoining torus elements.
The $\Z[v,v^{-1}]$-span of the $u_M$ is its integral form.

The order in \eqref{eq:hall-product-prelim} determines the flag
convention used below. If $\dim M_j=\mathbf a_j$, then
\begin{equation}\label{eq:hall-flags-prelim}
 u_{M_L}\cdots u_{M_1}
 =v^{\sum_{p<q}\langle\mathbf a_q,\mathbf a_p\rangle}
       \sum_X F_{M_L,\ldots,M_1}^{X}(q)u_X,
\end{equation}
where $F_{M_L,\ldots,M_1}^{X}(q)$ counts flags of subrepresentations
\[
 0=F_0\subseteq F_1\subseteq\cdots\subseteq F_L=X,
 \qquad F_j/F_{j-1}\cong M_j.
\]
In particular, the rightmost factor gives the bottom quotient of the
flag. Formula \eqref{eq:hall-flags-prelim} follows by repeatedly
applying \eqref{eq:hall-product-prelim} and using bilinearity of the
Euler form.

\subsubsection{The normalized basis and Green's pairing.}
Let $a_M(q)\in\Z[q]$ be the automorphism polynomial, so
$a_M(q)=|\Aut(M)(\F_q)|$ at finite-field specializations. It is monic
of degree $h(M)$. We use the normalized basis of PBW type
\begin{equation}\label{eq:hall-pbw-prelim}
 \widetilde u_M:=v^{h(M)-|M|}u_M.
\end{equation}
Thus $f_M$ and $\widetilde u_M$ denote the same normalized element;
$u_M$ denotes the unnormalized basis element.
In Hubery's normalization, Green's pairing is the symmetric
$\Q(v)$-bilinear form
\begin{equation}\label{eq:hall-green-prelim}
 \langle u_M,u_N\rangle
   =\delta_{MN}\frac{q^{|M|}}{a_M(q)},
 \qquad
 \langle \widetilde u_M, \widetilde u_N \rangle
   =\delta_{MN}\frac{q^{h(M)}}{a_M(q)}.
\end{equation}
It is nondegenerate in every homogeneous component.

For a dimension vector $\mathbf a=(a_i)$, let
$A_{\mathbf a}=\bigoplus_i S_i^{\oplus a_i}$ be the corresponding
semisimple representation. Then
\[
 \widetilde{u}_{A_{\mathbf a}}
   =q^{\sum_i\binom{a_i}{2}}u_{A_{\mathbf a}}.
\]
For a nonnegative integer $r$, we abbreviate $A_{r\delta}$ to $A_r$
and put
\begin{equation}\label{eq:hall-E-prelim}
 E_r=\widetilde{u}_{A_r}=q^{n\binom r2}u_{A_r}.
\end{equation}
We set $E_0=1$ and $E_r=0$ for $r<0$, as needed in determinant
expressions.

\subsection{Canonical and dual canonical bases.}
The Hall bar involution is the semilinear algebra involution satisfying
\[
 \overline v=v^{-1},\qquad
 \overline{\widetilde{u}_{A_{\mathbf a}}}=\widetilde{u}_{A_{\mathbf a}}
 \quad\text{for every semisimple }A_{\mathbf a}.
\]
Its geometric construction and the resulting canonical basis are
recalled in \cite{Schiffmann4,Lusztig1}; for cyclic quivers see
\cite[Section 5.4]{Hubery2}, \cite{Lusztig3}.
Write $N\prec M$ when $O_N$ is contained in
$\overline{O_M}\setminus O_M$. The canonical basis is characterized by
\begin{equation}\label{eq:hall-canonical-prelim}
 \overline{b_M}=b_M,\qquad
 b_M=\widetilde{u}_M+\sum_{N\prec M}p_{N,M}(v)\widetilde{u}_N,
 \quad p_{N,M}(v)\in v^{-1}\Z[v^{-1}].
\end{equation}
Geometrically, $b_M$ corresponds to the perverse-normalized
intersection complex of $\overline{O_M}$. In particular,
$b_{A_{\mathbf a}}=f_{A_{\mathbf a}}$, since a semisimple orbit has
no proper degenerations. The dual canonical basis is defined by
\[
 \langle b_M^*,b_N\rangle=\delta_{MN}.
\]
We write $[u_M]z$, $[\widetilde{u}_M]z$, and $[b_M]z$ for the corresponding
coefficients of an element $z$.

In a fixed dimension vector $\mathbf d$, let
$p=(p_{N,M}(v))$ be the canonical-to-PBW transition matrix, with
$p_{M,M}=1$ and $p_{N,M}=0$ unless $N=M$ or $N\prec M$. Its rows
are indexed by PBW labels and its columns by canonical labels.

\begin{Lem}[Dual basis coefficients]\label{lem:dual}
For $\dim M=\mathbf d$, the dual canonical element has expansion
\begin{equation}\label{eq:dualc}
 b_M^*=\sum_{\dim N=\mathbf d}(p^{-1})_{M,N}\,
          a_N(q)v^{-h(N)-|\mathbf d|}u_N.
\end{equation}
Here $p^{-1}$ is the inverse of the transition matrix in
\eqref{eq:hall-canonical-prelim}.
\end{Lem}
\begin{proof}
Write $b_M^*=\sum_X c_X f_X$. By \eqref{eq:hall-green-prelim},
the duality conditions are
\[
 \sum_X p_{X,N}(v)c_X\frac{q^{h(X)}}{a_X(q)}=\delta_{MN}.
\]
Multiplying by $p^{-1}$ gives
$c_X=(p^{-1})_{M,X}a_X(q)q^{-h(X)}$.
Substituting \eqref{eq:hall-pbw-prelim} yields \eqref{eq:dualc}.
\end{proof}

Notice that since $p_{N,M}$ is unitriangular and for $N\succ M, p_{N,M}=0$, so $(p^{-1})_{N,M}=0$ unless $N\preceq M$.

\paragraph{Completely periodic labels and the center.}
A multipartition $\boldsymbol\lambda=(\lambda^{(i)})_{i\in I}$
labels the representation
\[
 M_{\boldsymbol\lambda}
   =\bigoplus_{i\in I}\ \bigoplus_{s\geq1}
          I_{[i;\lambda_s^{(i)}]},
\]
with zero parts omitted. A label is completely periodic when the
partitions $\lambda^{(i)}$ are all equal. Equivalently, for each chain
length, its multiplicity is independent of the socle vertex. For an
ordinary partition $\lambda$, write
$\ovr{\lambda}=(\lambda,\ldots,\lambda)$ and abbreviate
$b_{M_{\ovr{\lambda}}}$ to $b_{\ovr{\lambda}}$; this representation
has dimension vector $|\lambda|\delta$.

Let $Z_n$ be the center of $H_n$. Schiffmann's description
\cite[Section 2.4]{Schiffmann1}, \cite[Theorem 18]{Hubery2} gives
\begin{equation}\label{eq:hall-center-prelim}
 \begin{aligned}
 Z_n&=\bigoplus_{\lambda}\Q(v)b_{\ovr{\lambda}}^*,\\
 Z_n^\perp&=\operatorname{span}_{\Q(v)}
       \{b_M:M\text{ is not completely periodic}\}.
 \end{aligned}
\end{equation}
The orthogonal complement is taken with respect to Green's pairing.
Degree by degree, we have $H_n=Z_n\oplus Z_n^\perp$. We denote the
orthogonal projection by $\operatorname{pr}_{Z_n}:H_n\to Z_n$; it is also written $p$
when $\pi$ denotes an incidence map. Thus
\[
  \operatorname{pr_{Z_n}}(z)=z\quad(z\in Z_n),\qquad \ker\operatorname{pr}_{Z_n}=Z_n^\perp.
\]
In particular, $\operatorname{pr}_{Z_n}(b_M)=0$ for every $M$ that is not completely
periodic, and the bases
$\{\operatorname{pr}_{Z_n}(b_{\ovr{\lambda}})\}$ and $\{b_{\ovr{\lambda}}^*\}$ of
$Z_n$ are dual.

For $n\geq2$, let $C_n$ be the composition subalgebra generated by
$u_{S_i}$, $i\in I$; it is isomorphic to the positive part of
$U_v(\widehat{\mathfrak{sl}}_n)$. For $n=1$, put $C_1=\Q(v)$.
The multiplication isomorphism $H_n\cong C_n\otimes Z_n$ is
compatible with the pairings \cite[Theorem 17]{Hubery2}. Under this
isomorphism,
\[
 \operatorname{pr_{Z_n}}=\varepsilon_{C_n}\otimes\operatorname{id}_{Z_n},
\]
where $\varepsilon_{C_n}$ takes the constant term. Consequently,
$\operatorname{pr_{Z_n}}$ is an algebra homomorphism. When $n=1$, $H_1=Z_1$ and $\operatorname{pr_{Z_n}}$
is the identity.
\subsection{Symmetric functions and the central embedding.}\label{sec:symmetricfunction}
Let $\Lambda_K$ be the ring of symmetric functions over a field $K$
of characteristic zero. We use $p_r,e_r,h_r,m_\lambda,s_\lambda$
for the power-sum, elementary, complete, monomial, and Schur
functions. The conjugate partition is denoted by $\lambda'$, and
$\ell(\lambda)$ denotes the number of nonzero parts.
With a parameter $t$, the deformed Hall pairing is
\begin{equation}\label{eq:hall-symmetric-pairing-prelim}
 \langle p_\lambda,p_\mu\rangle_t
   =\delta_{\lambda\mu}\,z_\lambda
      \prod_{j=1}^{\ell(\lambda)}(1-t^{\lambda_j})^{-1},
 \qquad z_\lambda=\prod_{r\geq1}r^{m_r(\lambda)}m_r(\lambda)!,
\end{equation}
where $p_\lambda=\prod_jp_{\lambda_j}$ and $m_r(\lambda)$ is the
multiplicity of the part $r$. The cyclic symmetric functions are
defined by
\[
 \sum_{r\geq0}c_r(t)z^r
   =\exp\left(\sum_{r\geq1}\frac{1-t^r}{r}p_rz^r\right).
\]
Set $e_0=h_0=c_0(t)=1$, and set these functions to zero for negative
indices, and empty determinants have value one. The dual Schur functions $S_\lambda(t)$ satisfy
\[
 \langle S_\lambda(t),s_\mu\rangle_t=\delta_{\lambda\mu},
 \qquad
 S_\lambda(t)=\det\big(c_{\lambda_i-i+j}(t)\big)
                    _{1\leq i,j\leq\ell(\lambda)}.
\]
We also use the two Jacobi--Trudi identities
\[
 s_\lambda
 =\det\big(h_{\lambda_i-i+j}\big)_{1\leq i,j\leq\ell(\lambda)}
 =\det\big(e_{\lambda'_i-i+j}\big)_{1\leq i,j\leq\lambda_1}.
\]
These symmetric-function conventions are those of
\cite[Sections 2.5--2.7]{Hubery2}.

After setting $t=q^{-n}=v^{-2n}$ and extending scalars, Hubery's
central embedding is a pairing-preserving algebra isomorphism
\begin{equation}\label{eq:hall-central-map-prelim}
 \Phi_n:\Lambda_{\Q(v)}\xrightarrow{\sim}Z_n,
 \qquad \Phi_n(c_r(t))=x_r\quad(r\geq1).
\end{equation}
The elements $x_r$ are algebraically independent central generators
of degree $r\delta$ \cite[Theorem 17]{Hubery2}. We use the
conventions $x_0=1$ and $x_r=0$ for $r<0$. In particular,
\[
 \langle\Phi_n(F),\Phi_n(G)\rangle
      =\left.\langle F,G\rangle_t\right|_{t=q^{-n}}.
\]
The functions $s_\lambda$ and $S_\lambda(t)$, together with the two
dual bases of $Z_n$ above, are the objects compared in Conjecture~19.

\section{The one row case $\lambda = (r)$}\label{onerowcase}

In this section, we proof the case where $x_r = b_{\ovr{(r)}}^\ast$, this is also one part of the Conjecture 19 in \cite{Hubery2}. The idea of the proof is first we prove that supports of $x_r$ = supports of $b_{\ovr{(r)}}^*$, then we prove structure constants on each side are equal. The proof of this part is done by the author solely. 

\subsection{The support lemma} \label{sec:support}

\subsubsection{The degeneration order and orbit dimension}\label{sec:order}

For a dimension vector $\mathbf{d}=(d_i)_{i\in\Z/n\Z}$ the base-change group
$\GL_{\mathbf{d}}=\prod_i\GL_{d_i}$ acts on the representation space
$Rep^{nil}_{\mathbf d}(\cyclic)$; write
$O_M$ for the orbit of a module $M$ and $\overline{O_M}$ for its closure. The degeneration (affine Bruhat) order is $N\prec M$ if
$O_N\subseteq \overline{O_M}$.

The following theorem is from \cite{B,Z}.

\begin{Thm}\cite{B, Z}\label{Thm:Bongartz}
\label{lem:order}
For nilpotent modules $N,M$ of the same dimension vector,
\begin{equation}
O_N\subseteq\overline{O_M}
\iff \dim\Hom(N,X)\ge\dim\Hom(M,X)\ \text{for all }X,
\end{equation}
and it suffices to test $X=I_{[j;l]}$ over all interval modules. Equivalently (apply
the criterion to the dual modules, using $\dim\Hom(N,X)=\dim\Hom(DX,DN)$),
\begin{equation}
O_N\subseteq\overline{O_M}
\iff \dim\Hom(X,N)\ge\dim\Hom(X,M)\ \text{for all }X .
\end{equation}
\end{Thm}

\begin{proof}[References]
The Hom-form of the degeneration order is the criterion of Bongartz \cite{B} (and Riedtmann
\cite{R} for quivers with relations; see also Zwara \cite{Z}).
\end{proof}

Throughout, let $M_r = I_{[0;r]}\oplus...\oplus I_{[n-1;r]}$, clearly $\dim M_r = r\delta$ and $\soc(M_r)$ is square-free. Let's study cases related to our conjecture. 

\begin{Lem}[Dimension bound]\label{lem:bound}
If $M=\bigoplus_i I_{[i;m_{i}]}$ has dimension $r\delta$, then for all $j,l$
\begin{equation}
\dim\Hom\big(M,\,I_{[j;l]}\big)\le \min(r,l)=\dim\Hom\big(M_r,\,I_{[j;l]}\big).
\end{equation}
\end{Lem}

\begin{proof}
By \eqref{eq:hom2} the left side is $\#\{u\ge0: 1\le m_{j-u}-u\le l\}$. For the bound by
$r$: if $1\le m_{j-u}-u\le l$ then $m_{j-u}\ge u+1$, so the interval $I_{[j-u;m_{j-u}]}$
contains a basis element at vertex $(j-u)+u=j$ (position $u$ from its socle), and
distinct $u$ give distinct basis position, hence distinct basis elements at vertex $j$. Since
$\dim M=r\delta$, there are exactly $r$ basis elements of $M$ at vertex $j$; hence at most
$r$ such $u$. For the bound by $l$: if $1\le m_{j-u}-u\le l$ then the top
$S_{j-u+m_{j-u}-1}$ of the interval $I_{[j-u;m_{j-u}]}$ lies in the arc
$\{j,j+1,\dots,j+l-1\}$. Since $\dim M=r\delta$, the multiplicity of $S_i$ in the top equals the multiplicity of $S_{(i+1)}$ in the socle. Hence the top is square-free. For an admissible $u$ put $t(u)=m_{(j-u)}-u$, which belongs to ${1,...,l}.$ If $t(u)=t(u')$, the corresponding chains have the same top vertex $j+t(u)-1$. Square-freeness of the top forces the same chain, so the lengths $m_{(j-u)}$ and $m_{(j-u')}$ agree. Equality of $t$ then gives $u=u'$. Thus $u \rightarrow t(u)$ is injective and there are at most $l$ admissible $u$. The equality for $M_r$ is \eqref{eq:homdiag}.
\end{proof}

So by theorem \ref{Thm:Bongartz}, we have that if $M$ is soc-square-free and $\dim M=r\delta$, then $M_r\preceq M$. The following give a if and only if condition. 

\begin{Thm}[Support lemma]\label{thm:support}
For any nilpotent module $M$ of dimension $r\delta$,
\begin{equation}
O_{M_r}\subseteq\overline{O_M}\iff M\text{ is soc-square-free}.
\end{equation}
So $M_r\preceq M$ if and only if $M$ is soc-square-free and $\dim M=r\delta$
\end{Thm}

\begin{proof}
($\Rightarrow$) If $O_{M_r}\subseteq\overline{O_M}$, the dual form of Lemma~\ref{lem:order} gives
$\dim\Hom(X,M_r)\ge\dim\Hom(X,M)$ for all $X$. Taking $X=S_j$ (a simple), the left side
is $\dim\Hom(S_j,M_r)=1$: the socle of $M_r=\bigoplus_i I_{[i;r]}$ is $\bigoplus_i S_i$,
so $S_j$ occurs exactly once. Since the multiplicity of $S_j$ in $\soc(M)$ equals
$\dim\Hom(S_j,M)$, it is $\le 1$. Hence $M$ is soc-square-free.

($\Leftarrow$) If $M$ is soc-square-free, $M=\bigoplus_i I_{[i;m_i]}$, and Lemma~\ref{lem:bound} gives that \[\dim\Hom(M,I_{[j;l]})\le\dim\Hom(M_r,I_{[j;l]})\] for all $j,l$. By Lemma~\ref{lem:order}, $O_{M_r}\subseteq\overline{O_M}$.
\end{proof}

\begin{Remark}
Denote $\mathcal{SS}=$\{M is soc-square-free and $\dim M=r\delta$\}. The support lemma says $\overline{O_{M_r}}=\bigcap_{M\in\mathcal{SS}}\overline{O_M}$ (one inclusion
by the theorem, the other since $M_r\in\mathcal{SS}$). 
\end{Remark}

\subsection{The one-row case}

\emph{Hubery's element.} We follow Hubery in \cite{Hubery1,Hubery2} for the definition of $x_r$ : for $M\in\mathcal{SS}$,
with $h(M)=\dim\End(M)$, $a_M(q)=|\Aut(M)|$
\begin{equation}\label{eq:x_r}
    x_r=\sum_{M\in \mathcal{SS}}(-1)^{rn+h(M)}v^{-2rn}a_M(v^2)u_M
\end{equation}
Recall that Hall algebra of nilpotent cyclic quiver representations are $H_n \cong C_n\otimes Z_n$, and $\{x_r\}\in Z_n$ are generators. 

Meanwhile, by \cite{Schiffmann1}, $Z_n \cong \bigoplus_{\lambda} \mathbb Q[q,q^{-1}]b^\ast_{\ovr{\lambda}}$, where as in \cite{Schiffmann1,VaragnoloVasserot}
\begin{equation}
   b_\mathbf{m} = \sum_{i,n}v^{-i+\dim O_\mathbf{m}-\dim O_n}\dim H^i_{O_n}(IC_{\overline{O_\mathbf{m}}})v^{\dim O_n}\mathbf 1_{O_n}
\end{equation}
where $\mathbf 1_{O_M}$ is the characteristic function on $O_M$. One question of conjecture 19 in \cite{Hubery2} is to prove that $x_r = b^\ast_{\ovr{(r)}}$.

By equation \ref{eq:dualc}, $b^\ast_{\ovr{(r)}} (=b^\ast_{M_r})$ has supports $\{N: M_r\preceq N\}$, theorem \ref{thm:support} shows that $\{N: M_r\preceq N\} = \mathcal{SS}$, so supports $x_r$ = supports $b_{\ovr{(r)}}^*$. In the following we prove that $[u_M] x_r = [u_M] b_{\ovr{(r)}}^\ast$, hence that $b^{\ast}_{\ovr{(r)}}=x_r$.

\begin{Thm}[Henderson's inverse-KL identity]\label{thm:henderson}
(Henderson \cite{He}, Theorem~1.2, its part (1.8), and \S1 (1.7).) Let $k\ge1$, and let
$\widetilde S_k$ be the affine symmetric group acting on $\Z^k$ by the dot action
$(w\cdot\lambda)_i-i=\lambda_{w^{-1}(i)}-w^{-1}(i)$, where $s_0$ acts by
$(s_0\cdot\lambda)_1=\lambda_k-k+1+n$ and $(s_0\cdot\lambda)_k=\lambda_1-1+k-n$,
fixing the other coordinates; write
$\widetilde D_k=\{\lambda\in\Z^k:\lambda_1-1\ge\lambda_2-2\ge\cdots\ge\lambda_k-k\ge\lambda_1-1-n\}$.
For $\lambda,\mu\in\widetilde D_k$ with $\lambda\supseteq\mu$ componentwise define the
multisegment
$\lambda/\mu=\sum_{i=1}^{k}\,[\mu_i-i+1\,;\,\lambda_i-\mu_i]$ (empty segments $[s+1,s]$
ignored), where $[a;l]$ denotes the interval symbol of an interval module, 
i.e.\ $I_{[a;l]}$. Let
$\widetilde S_k[\lambda,\mu]=\{w\in\widetilde S_k:\lambda\supseteq w\cdot\mu\}$ and let
$\widetilde S_k[\lambda,\mu]^\circ=\{w\in\widetilde S_k[\lambda,\mu]: w$ has maximal length in
$\widetilde W_\lambda w\widetilde W_\mu\}$, where $\widetilde W_\lambda,\widetilde W_\mu$ are the
stabilizers of $\lambda,\mu$ for the dot action (finite parabolic subgroups of
$\widetilde S_k$). Then:
\begin{enumerate}
\item the map $\omega \mapsto\lambda/(\omega \cdot\mu)$ is an isomorphism of posets between
$\widetilde S_k[\lambda,\mu]^\circ$ (Bruhat order) and the degeneration poset
$\{M:\lambda/\mu \preceq M\}$ on nilpotent modules of the same dimension vector;
\item $IC_{\lambda/(w\cdot\mu),\,\lambda/(w'\cdot\mu)}=P_{w,w'}$ for all
$w,w'\in\widetilde S_k[\lambda,\mu]^\circ$;
\item \emph{(trivial stabilizers only)} if in addition $\lambda$ and $\mu$ have trivial stabilizers
for the dot action --- the integers $\lambda_i-i$, $i=1,\dots,k$, are pairwise incongruent modulo
$n$, and likewise for $\mu$ --- then $\widetilde W_\lambda=\widetilde W_\mu=\{1\}$, so
$\widetilde S_k[\lambda,\mu]^\circ=\widetilde S_k[\lambda,\mu]$, and
$IC^{\langle-1\rangle}_{\lambda/\mu,\,\lambda/(w\cdot\mu)}=\varepsilon(w)$
for all $w\in\widetilde S_k[\lambda,\mu]$,
\end{enumerate}
where $IC^{\langle-1\rangle}$ denotes the inverse matrix of the IC matrix and $\varepsilon$ the sign character of $\widetilde S_k$.
Parts (i) and (ii) hold for \emph{arbitrary} stabilizers; only (iii) is restricted as stated.
The multipartition standard form of the one-row case treated in this section has trivial
stabilizers, so all three parts apply here.
\end{Thm}

\begin{Remark}[IC and PBW normalizations]\label{rem:normal}
In a fixed dimension vector, Henderson's
polynomial $IC_{N,M}(q)$ uses the intersection complex normalized
in degree zero on the open orbit \cite[Section 1]{He}. Passing to
perverse normalization and the PBW basis
\eqref{eq:hall-pbw-prelim} gives, with $q=v^2$,
\begin{equation}\label{eq:normal}
 p_{N,M}(v)=v^{\dim O_N-\dim O_M}IC_{N,M}(v^2).
\end{equation}
Consequently, the inverse transition matrix satisfies
\begin{equation}\label{eq:normal-inverse}
 (p^{-1})_{N,M}
   =v^{\dim O_N-\dim O_M}IC^{\langle-1\rangle}_{N,M}(v^2),
\end{equation}
where $IC^{\langle-1\rangle}$ denotes the inverse of the IC
polynomial matrix.
\end{Remark}

\begin{Lem}[Standard form of $M_r$]\label{lem:standardform}
Let $\lambda=(r+n,\dots,r+n)$ and $\mu=(n,\dots,n)$ in $\Z^n$. Then
$\lambda,\mu\in\widetilde D_n$ have trivial stabilizers, $\lambda\supseteq\mu$, and
\[
\lambda/\mu=\sum_{j=1}^{n}\,[n+1-j\,;\,r]
=\sum_{j=1}^{n}I_{[n+1-j\,;\,r]}=\bigoplus_{i\in\Z/n}I_{[i;r]}=M_r .
\]
By theorem~\ref{thm:henderson}(i), $\widetilde S_n[\lambda,\mu]\rightarrow \mathcal{SS},\,w\mapsto\lambda/(w\cdot\mu)$ is a poset
isomorphism , and by theorem \ref{thm:henderson}(iii),
\[
IC^{\langle-1\rangle}_{M_r,\,M}=\varepsilon(w_M)\qquad(M\in\mathcal{SS}),
\]
where $w_M$ is the unique $w\in\widetilde S_n[\lambda,\mu]$ with
$\lambda/(w\cdot\mu)=M$.
\end{Lem}

\begin{proof}
$\lambda_j-j=r+n-j$ decreases from $r+n-1$ to $r$, and
$\lambda_n-n=r\ge r-1=\lambda_1-1-n$, so $\lambda\in\widetilde D_n$; the values
$r+n-1,\dots,r$ are consecutive, hence pairwise incongruent mod $n$, so the
stabilizer of $\lambda$ is trivial. Similarly $\mu_j-j=n-j$ decreases from $n-1$ to
$0\ge-1=\mu_1-1-n$, with trivial stabilizer, and $r+n\ge n$ gives
$\lambda\supseteq\mu$. The segment $[n+1-j\,;\,r]$ has socle $S_{n+1-j}$ and
top $S_{r+n-j}$, length $r$ and equals $I_{[n+1-j\,;\,r]}$; as $j$ runs from
$1$ to $n$ the socles run through all of $\Z/n$ once, so the sum is $M_r$.
\end{proof}

\begin{Thm}[The inverse-Kazhdan--Lusztig identity]\label{thm:invKL}
For all $n,r\ge1$ and all $M\in\mathcal{SS}$,
\[
(p^{-1})_{M_r,M}=(-1)^{rn+h(M)}\,v^{h(M)-rn}
\]
\end{Thm}

\begin{proof}
If $n=1$, then $\mathcal{SS}=\{M_r\}$ and the assertion is $1=1$.
Assume $n\geq2$. For the standard form of Lemma~\ref{lem:standardform},
the row and column blocks in Henderson's matrix construction are
singletons, so the reduced matrix length is $\ell(w_M)$.
The orbit-dimension formula \cite[Theorem 5.2(1)]{He} and preservation
of length differences under the cancellation used in that construction
\cite[Proposition 4.4(2)]{He} give
\[
 \ell(w_M)=\dim O_M-\dim O_{M_r}=rn-h(M).
\]
The last equality follows from Lemma~\ref{lem:orbitdim} and
$h(M_r)=rn$, by \eqref{eq:homdiag}. Consequently,
\[
 \varepsilon(w_M)=(-1)^{\ell(w_M)}
                 =(-1)^{rn-h(M)}=(-1)^{rn+h(M)}.
\]
By the inverse normalization formula \eqref{eq:normal-inverse} and
Lemma~\ref{lem:standardform},
\begin{align*}
 (p^{-1})_{M_r,M}
   &=v^{\dim O_{M_r}-\dim O_M}
          IC^{\langle-1\rangle}_{M_r,M}(v^2)\\
   &=\varepsilon(w_M)\,v^{h(M)-rn}\\
   &=(-1)^{rn+h(M)}\,v^{h(M)-rn}. \qedhere
\end{align*}
\end{proof}

\begin{Thm}[Conjecture~19 in the one-row case]\label{thm:one-row}
For all $n,r\ge1$, in $\Rep{\cyclic}$, Let $M_r = \bigoplus_{i\in \Z/n\Z}I_{[i;r]}$, we abbreviate $b^{\ast}_{M_r}$ as $b^\ast_{\ovr{(r)}}$, then 
\begin{equation}\label{eq:conj}
 b^\ast_{\ovr{(r)}}=x_r
\end{equation}
\end{Thm}

\begin{proof}
By Theorem~\ref{thm:support} both sides of \eqref{eq:conj} have support in
$\mathcal{SS}$. By theorem \ref{thm:invKL} and theorem \ref{lem:dual} for $M\in \mathcal{SS}$, the coefficient of
$u_M$ in $b^{\ast}_{M_r}$ is 
\[
  [u_M]b^\ast_{M_r} = (p^{-1})_{M_r,M}\,a_M\,v^{-h(M)-rn}
\] 
If we apply theorem \ref{thm:invKL}, we have 
\[
  [u_M]b^\ast_{M_r} = (-1)^{rn}v^{-2rn}(-1)^{h(M)}a_M
\]

while by \ref{eq:x_r} the coefficient of $u_M$ in
$x_r$ is
\[
  [u_M]x_r = (-v^{-2})^{rn}(-1)^{h(M)}a_M
\]
hence $[u_M]b^{\ast}_{M_r}=[u_M]x_r$. This proves the theorem.
\end{proof}

\section{A geometric proof for general $\ovr{\lambda}$}

We now move on to prove conjecture 19 for a general completely periodic $\ovr{\lambda}=(\lambda,\dots,\lambda)$. This is a proof by geometric method. 

\subsection{socle resolutions}

The construction in this subsection is similar to \cite[Theorem 1]{Schiffmann2}. Fix a graded space $V=\oplus_i V_i$ of dimension vector $\mathbf{d}$. Consider the following variety of flags
\[
  0=F_0\subset F_1\subset\dots\subset F_L=V, \, \dim(F_j/F_{j-1})=a_j
\]
with each $F_j$ a $\Z/n\Z$-graded vector space, $\sum_{j=1}^L a_j=\mathbf{d}$. For each $F_j$, its component at vertex $i$ is denoted as $F_j(i).$ We denote such variety of flags as $F_\bullet$. Define as in \cite[Theorem 1]{Schiffmann2}, \cite[1.4, 1.5]{Lusztig1}
\begin{equation}\label{eq:chi}
  \chi=\{(T,F_\bullet): T_iF_j(i)\subseteq F_{j-1}(i-1)\}\quad\text{for every }i,j.
\end{equation}
Because 
\begin{equation}\label{eq:strict}
 T_iF_j(i)\subseteq F_{j-1}(i-1) \quad\text{for every }i,j.
\end{equation} 
so each $Q_j=F_j/F_{j-1}$ is a well-defined quotient representation, and the induced arrow map is 
\[
  \bar{T_i}:Q_j(i)=\frac{F_j(i)}{F_{j-1}(i)}\rightarrow Q_j(i-1)=\frac{F_j(i-1)}{F_{j-1}(i-1)}.
\] 
For $x\in F_j(i)$, equation \eqref{eq:strict} gives $T_i x\in F_{j-1}(i-1)$, hence $\bar{T_i}=0$ for every vertex $i$. For $Rep^{nil}_{\mathbf d}(\cyclic)$, simple objects are $S_i$, with one-dimensional at vertex $i$ and all arrows zero. Since all arrows of $Q_j$ are zero for each vertex $i$ and $\dim Q_j(i)=a_j(i)$, choosing bases at vertices gives 
\[
  Q_j=\bigoplus_i S_i^{\oplus a_j(i)}
\]
Thus $Q_j$ is semisimple. Conversely, if there is a flag of subrepresentations and $Q_j\cong \bigoplus_i S_i^{\oplus a_j(i)}$, then every induced arrow map is $0$, which is exactly \ref{eq:strict}. So condition \ref{eq:strict} is equivalent to requiring these semisimple quotient isomorphism types. For the case where $a_j=m_j\delta$, $F_j/F_{j-1}=\bigoplus_i S_i^{\oplus m_j}$. 

Let $\mathcal N_d$ be the nilpotent representation variety, and $\mathcal B$ be the variety of all graded flags of type $(a_i)$, we have the following 
\begin{align*}
  \mathcal B \overset{\tau}{\longleftarrow}&\chi  \overset{\pi}{\longrightarrow} \mathcal N_d, \\ F_\bullet\longleftarrow (T,&F_\bullet) \longrightarrow T
\end{align*}
Map $\pi$ is proper because each $F_\bullet$ is projective and \ref{eq:strict} is closed. The other projection $\tau$ makes $\chi$ a vector bundle over $\mathcal B$. Because $\mathcal B=\prod_{i\in \Z/n\Z}\mathcal F_i$, where $\mathcal F_i$ is the flag variety of the following
\[ 
  0=F_0(i)\subseteq F_1(i)\subseteq\dots \subseteq F_L(i)=V_i, \quad \dim F_j(i)/F_{j-1}(i)=a_j(i).
\]
Then the dimension of $\mathcal B$ is:
\begin{align*}
\dim \mathcal B & =\sum_i\dim \mathcal F_i \\
                & =\sum_i\sum_p a_p(i)(\dim V_i-\sum_{j\le p}a_j(i))\\
                & =\sum_i\sum_p a_p(i)\sum_{j>p}a_j(i)\\
                & =\sum_i\sum_{p<j}a_p(i)a_j(i).
\end{align*}
We will denote $B = \dim \mathcal B = \sum_i\sum_{p<j}a_p(i)a_j(i)$. For a fixed $\mathcal B$, $\chi$ is a vector bundle over $\mathcal B$. Choose a decomposition of $V_i = \bigoplus_{q=1}^L W_q(i)$ adapted to $F$:
\[
  F_j(i) = \bigoplus_{p\le j}W_p(i), \quad \dim W_p(i)=a_p(i)
\]
The requirement
\[
  T_iW_p(i)\subseteq F_{p-1}(i-1)=\bigoplus_{q\le p-1}W_q(i-1)
\]
forces that
\[
  T_{i,pq}: W_p(i)\rightarrow W_q(i-1), \quad q\le p-1
\]
so the rank of this vector bundle is $\sum_i\sum_{q<p}a_q(i-1)a_p(i)$. We will denote $C=\sum_i\sum_{q<p}a_q(i-1)a_p(i)$. So
\begin{equation}\label{eq:dimofchi}
  \dim \chi = B+C = \sum_i\sum_{p<j}a_p(i)a_j(i)+\sum_i\sum_{p<q}a_p(i-1)a_q(i)
\end{equation}

\begin{Prop} \label{prop:socle-resolution} \cite[\S1.4, Proposition 1.1]{Schiffmann2}
  For a nilpotent representation $X$, let 
\begin{equation}\label{eq:socle-layers}
  a_j(i)=\dim(\ker T^j\cap V_i)-\dim(\ker T^{j-1}\cap V_i).
\end{equation} 
Then $\pi:\chi\rightarrow \overline{O_X}$ is a resolution of singularities, and its fiber over each point of $O_X$ is the single socle flag $F_j=\ker T^j.$
\end{Prop}

\begin{proof}
  By equation \eqref{eq:strict}, $T^kF_j\subseteq F_{j-k}$ for $0\le k\le j$, so $F_j\subseteq \ker T^j$. The dimension counting forces $F_j=\ker T^j$, so $F_\bullet$ is unique. By \cite[\S1.4, Proposition 1.1]{Schiffmann2}, this $\pi$ is a resolution of singularities, and $\pi(\chi) = \overline{O_X}$.
\end{proof}

Let $m_l(i)$ be the number of length-$l$ interval modules with socle at $i$. so we have 
\[
  a_j(i)=\sum_{l\ge j}m_l(i-j+1).
\] For every layer $j$, $i\mapsto a_j(i)$ is constant for all $i$ exactly when $m_l(i)$ is constant. Since if we set $b_j(s)=\sum_{l\ge j}m_l(s)$, then $a_j(i)=b_j(i-j+1)$. So for a fixed $j$, $a_j(i)$ is independent of $i$ iff $b_j(s)$ is constant for every $s$. We have $m_j(i)=b_j(i)-b_{j+1}(i)$, so $a_j(i)$ is constant forces $m_j(i)$ is constant for every $i$. So 
\begin{equation}\label{eq:uniform-iff}
 \text{ $\forall i,\, a_j(i)$ are the same for every $j$}\quad\Longleftrightarrow\quad
 X\text{ is completely periodic}.
\end{equation}

\subsection{The corresponding element in Hall algebra}

We use the decomposition theorem for proper maps \cite{BBD}.
Write $\operatorname{IC}_X$ for the perverse-normalized intersection
complex of $\overline{O_X}$, extended by zero to the representation
space. Thus
\[
 \operatorname{IC}_X|_{O_X}
   =\Q_{O_X}[\dim O_X].
\]
For a graded flag type $a=(a_1,\ldots,a_L)$, write $\chi_a$ and
$\pi_a$ for the corresponding incidence variety and its projection
to the representation space, and set
\begin{equation}\label{eq:K}
 K_a=R(\pi_a)_!\Q_{\chi_a}[\dim\chi_a].
\end{equation}
We also write $K=K_a$, $\chi=\chi_a$, and $\pi=\pi_a$ when the
flag type is understood. Decompositions below are statements about
underlying geometric complexes. In the split graded Grothendieck
group we use the convention $[K[t]]=v^{-t}[K]$.

\begin{Lem}\label{lem:decompositionofK}
For every graded flag type $a$, there is a finite decomposition
\begin{equation}\label{eq:general-flag-decomposition}
 K_a\simeq
 \bigoplus_{Y,k}\operatorname{IC}_Y[k]\otimes V_{a,Y,k},
 \qquad m_{a,Y,k}:=\dim V_{a,Y,k}\geq0.
\end{equation}
Here $Y$ ranges over nilpotent representation types of dimension
$\mathbf d$, and $k$ ranges over integers.

If $a=a(X)$ is the socle-layer type of a representation $X$, as in
\eqref{eq:socle-layers}, put $K_X:=K_{a(X)}$. Then
\begin{equation}\label{eq:socle-summand}
 K_X\simeq\operatorname{IC}_X\oplus
   \bigoplus_{Y\prec X,\,k}
      \operatorname{IC}_Y[k]\otimes V_{a(X),Y,k}.
\end{equation}
In this socle-resolution case, the summand
$\operatorname{IC}_X$ occurs exactly once and without a shift.
\end{Lem}

\begin{proof}
For any flag type $a$, the variety $\chi_a$ is smooth, since it
is a vector bundle over the product of the vertex flag varieties,
and $\pi_a$ is proper. Hence
$\Q_{\chi_a}[\dim\chi_a]$ is the intersection complex of the source.
The decomposition theorem expresses its direct image as a finite
direct sum of shifted simple perverse sheaves.

The map $\pi_a$ is $\GL_{\mathbf d}$-equivariant. There are
finitely many nilpotent orbits in a fixed dimension vector, so
the summands have orbit-closure supports and equivariant local
systems on their open orbits. The stabilizer of a representation
$Y$ is $\Aut(Y)$, which is a nonempty open subset of the vector
space $\End(Y)$ and is therefore connected. Its component group
is trivial, so every irreducible equivariant local system on
$O_Y$ is the rank-one constant local system. The summands are
therefore the complexes $\operatorname{IC}_Y[k]$, giving
\eqref{eq:general-flag-decomposition}.

Now suppose $a=a(X)$. Proposition~\ref{prop:socle-resolution}
identifies $\pi_{a(X)}$ as a resolution of $\overline{O_X}$,
isomorphic over $O_X$, with the unique socle flag over each point
of that orbit. In particular, $\dim\chi_{a(X)}=\dim O_X$ and
\[
 K_X|_{O_X}=\Q_{O_X}[\dim O_X].
\]
Restricting the decomposition to $O_X$ shows that the only summand
with support $\overline{O_X}$ is one unshifted copy of
$\operatorname{IC}_X$. Every other support is an orbit closure
in $\overline{O_X}\setminus O_X$, which proves
\eqref{eq:socle-summand}.
\end{proof}

\begin{Lem}\label{lem:paving}
  The flag fiber $\pi^{-1}(X)$ has an affine paving whose cells can be chosen over the finite field. The cells of the paving are only depend on the chain multiplicities and the flag type, so with $q=v^2$ \[\sum_j\dim H^j(\pi^{-1}(X),\Q)v^j=\# \pi^{-1}(X)(\F_q)\]
\end{Lem}

\begin{proof}
  The affine-paving is according to \cite[Corollar 3.1]{Sauter}, \cite[Theorem 6.3]{Eberhardt}. The counting property is a general property of proper variety with affine-pavings over $\F_q$ \cite[2.5, 2.6]{Precup}.
\end{proof}

For a semisimple complex $M$ define its positive stalk character by 
\begin{equation}\label{eq:gamma}
 \gamma_{\mathbf d}(M)=v^{g(\mathbf d)-|\mathbf d|}
       \sum_X\left(\sum_j\dim H^j(M_x)v^j\right)u_X,
       \quad x\in\mathcal O_X.
\end{equation}
where $g(\mathbf{d})=\sum_i d_i^2,|\mathbf{d}|=\sum_id_i$. 

\begin{Prop}\label{prop:Kinproduct} Recall $K=(\pi)_!\Q_\chi[\dim\chi]$, we have the following
 \begin{equation}
  \gamma_{\mathbf d}(K)=f_{A_{a_L}}\cdots f_{A_{a_1}}, \quad \gamma_{\mathbf d}(\operatorname{IC_X})=b_X.
 \end{equation}
where $A_{a_j}=\bigoplus_i S_i^{a_j(i)}$, $f_X = v^{\dim \End(X)-\dim X}u_X$, 
\end{Prop}

\begin{proof}
  By lemma \ref{lem:paving} 
  \[
    \gamma_{\mathbf d}(K)=v^{g(\mathbf d)-|\mathbf d|-\dim\chi}\sum_X\#\pi^{-1}(X)(\F_q)u_X
  \] 
  Hall products $u_{A_{a_L}}\cdots u_{A_{a_1}}$ counts the number of flags
  \[
    0=F_0\subset F_1\subset\cdots\subset F_L=X, \quad F_j/F_{j-1}\cong A_{a_j}, \quad TF_j\subseteq F_{j-1}
  \] 
  These are exactly the points in $\pi^{-1}(X)$ and with the Hall twist, we have
  \[ 
   u_{A_{a_L}}\dots u_{A_{a_1}} = v^{\sum_{p<q}\langle a_q,a_p\rangle} \sum_X \sharp\pi^{-1}(X)(\F_q)u_X
  \]

  Because $f_{A_{a_j}}=v^{\dim \End(A_{a_j})-\dim A_{a_j}}u_{A_{a_j}}=v^{g(a_j)-|a_j|}u_{A_{a_j}}$, therefore
  \[
    f_{A_{a_L}}\dots f_{A_{a_1}}=v^{\sum_j(g(a_j)-|a_j|)+\sum_{p<q}\langle a_q,a_p\rangle}\sum_X\#\pi^{-1}(X)(\F_q)u_X
  \]
  Recall
  \[
    B=\sum_i\sum_{p<q}a_p(i)a_q(i),\quad C=\sum_i\sum_{q<p}a_q(i-1)a_p(i).
  \] 
  The Euler form 
  \[
    \langle a,b \rangle=\sum_i a(i)b(i)-\sum_i a(i)b(i-1)
  \] 
  so
  \[
    \sum_{p<q}\langle a_q, a_p\rangle = \sum_{p<q}\sum_i a_p(i)a_q(i)-\sum_{p<q}\sum_i a_q(i)a_p(i-1)= B-C
  \]
  Also
  \[
    g(\mathbf{d}) = \sum_i(\sum_j a_j(i))^2=\sum_j\sum_i(a_j(i))^2+2B = \sum_jg(a_j)+2B
  \]
  so 
  \[v^{\sum_j(g(a_j)-|a_j|)+\sum_{p<q}\langle a_q,a_p\rangle}=v^{g(\mathbf{d})-2B-|\mathbf{d}|+B-C}=v^{g(\mathbf{d})-|\mathbf d|-B-C}\]
  Recall \ref{eq:dimofchi} $\dim \chi = B+C$, so 
\begin{align*}
   f_{A_{a_L}}\dots f_{A_{a_1}} &= v^{\sum_j(g(a_j)-|a_j|)+\sum_{p<q}\langle a_q,a_p\rangle}\sum_X\#\pi^{-1}(X)(\F_q)u_X \\ 
    &= v^{g(\mathbf{d})-|\mathbf{d}|-\dim\chi}\sum_X\#\pi^{-1}(X)(\F_q)u_X \\ 
    &= \gamma_{\mathbf d}(K)
\end{align*}
 $\gamma_{\mathbf d}(\operatorname{IC_X})=b_X$ is clear \cite[1.8]{Schiffmann1}.
\end{proof}

\section{Fourier-Deligne transform}
\subsection{Fourier-Deligne transform}
Following \cite[Section 3.4]{Schiffmann4}. Fix $\mathbf{d}=r\delta$ and set 
\[
  E^+=\bigoplus_i \Hom(V_i, V_{i-1}), \quad
  E^-=\bigoplus_i \Hom(V_{i-1}, V_i)
\] Let $T_i\in \Hom(V_i, V_{i-1})$ and $S_i\in \Hom(V_{i-1}, V_i)$, ${i\in \Z/n\Z}$. Set $T=(T_i)$ and $S=(S_i)$, these spaces are paired with $\mathsf {m}(T,S)=\sum_i\tr(T_iS_i)$. Clearly $\mathsf {m}(T,S)$ is nondegenerate, so we can identify $E^-=(E^+)^\ast$. Fix a nontrivial additive character $\phi:\mathbb F_q\rightarrow \overline{\mathbb Q}_l^\ast$, $l\neq \operatorname{char}\mathbb F_q$, we have an associated Artin-Schreier sheaf $\mathcal L_\phi$. 

Denote projections 
\[
  E^+\overset{\operatorname{pr}_+}{\leftarrow}E^+\times E^-\overset{\operatorname{pr}_-}{\rightarrow} E^-
\]
Let $\mathsf F$ be the Fourier-Deligne transform, which is defined as
\begin{equation}\label{Fourier-Deligne}
  \mathsf F(K) = R{\operatorname{pr}_-}_!({\operatorname{pr}_+}^\ast K\otimes \mathsf{m}^*{\mathcal L_\phi})[\dim E^+](\frac{\dim E^+}{2})
\end{equation}
Because in general 
\[
  (Rf_!\mathcal A)_y=R\Gamma_c(f^{-1}(y), \mathcal A|_{f^{-1}(y)}).
\]
So for $\mathsf F(K)_S$ as in \eqref{Fourier-Deligne},
\[
  (\operatorname{pr}_-)^{-1}(S) = E^+\times \{S\}=E^+
\]
Meanwhile
\[
  ({\operatorname{pr}_+}^\ast K\otimes \mathsf{m}^\ast\mathcal L_\phi)|_{E^+} = K\otimes \mathsf{m}^*{\mathcal L_\phi}|_{E^+\times \{S\}} = K\otimes \mathsf{m}^*(-,S){\mathcal L_\phi}
\]
So we have
\begin{equation}\label{eq:stalkofFourier}
  \mathsf F(K)_S=R\Gamma_c(E^+, K\otimes \mathsf{m}^*(-,S){\mathcal L_\phi})[\dim E^+](\frac{\dim E^+}{2})
\end{equation}

\begin{Lem}\label{lem:cohonL}
  Recall $C=\sum_i\sum_{q<p}a_q(i-1)a_p(i)$, fix a $C-$dimensional linear subspace $L\subset E^+$. Define 
\[
  L^\perp = \{S\in E^-:\mathsf{m}(T,S)=0, \quad \forall T\in L\}.
\]
Then 
\[
  R\Gamma_c(L, \mathsf{m}^\ast(-,S) \mathcal L_\phi) \simeq
  \begin{cases}
     \overline{\mathbb Q_l}[-2C](-C), & S\in L^\perp, \\ 
     0, & S\notin L^\perp.
  \end{cases}
\]
\end{Lem}

\begin{proof}

  If $S\in L^\perp$, $\mathsf{m}(T,S)=0 , \forall T\in L$. So $\mathsf{m}(-,S)$'s Artin-Schreier pullback is constant. Then $\phi(m(T,S)) = \phi(0)=1$, so every character is $1$, so coefficient sheaf is constant.
  \[
    R\Gamma_c(L, \mathsf{m}^\ast(-,S) \mathcal L_\phi) = R\Gamma_c(L,\overline{\mathbb Q}_l)\simeq R\Gamma_c(\mathbb A^C,\overline{\mathbb Q}_l)\simeq \overline{\mathbb Q}_l[-2C](-C)
  \]

  If $S\notin L^\perp$, then $\mathsf{m }(-,S): T\mapsto \mathsf{m}(T,S)$ is a nonzero linear functional on $E^+$. Let $e\in L$ such that $\mathsf{m}(-,S)(e)=1$, then $L=\ker(\mathsf{m}(-,S)|_L)\oplus \operatorname{Span}\{e\}.$ Because $\dim L=C$, so $L\cong \ker(\mathsf{m}(-,S)|_L)\oplus\operatorname{Span}\{e\} = \mathbb{A}^{C-1}\oplus\mathbb{A}^1$. Every $T\in L$, there is $h\in \ker(\mathsf{m}(-,S)_L)$ and $t\in \overline{\mathbb F}_q$ such that $T=h+te$ and $(\mathsf{m}(-,S)|_L)(T)=t.$ So $\mathsf{m}(-,S)|_L$ is determined by a single coefficient $t$. Then $(\mathsf{m}(-,S)|_L)^\ast\mathcal L_\phi=({\overline{\mathbb Q_l}})_{\mathbb A^{C-1}}\boxtimes \mathcal L_\phi.$ The compact support Kunneth formula $R\Gamma_c(X\times Y, A\boxtimes B)=R\Gamma_c(X,A)\otimes_{\overline{\mathbb Q}}^L R\Gamma_c(Y, B)$ gives 
  \[
    R\Gamma_c(L,(\mathsf{m}(-,S)|_L)^\ast\mathcal L_\phi)=R\Gamma_c(\mathbb A^{C-1},(\overline{\mathbb{Q}})_{\mathbb A^{C-1}})\otimes R\Gamma_c(\mathbb A, \mathcal L_\phi)
  \]
  $\mathcal L_\phi$ is the Artin-Schreier sheaf, so $R\Gamma_c(\mathbb A, \mathcal L_\phi)=0,$ therefore 
  \[
    R\Gamma_c(L,(\mathsf{m}(-,S)|_L)^\ast\mathcal L_\phi)=0, \quad S\notin L^\perp
  \]
\end{proof}

Now apply lemma \ref{lem:cohonL} to equation \ref{eq:stalkofFourier}, we take a constant perverse sheaf on $L$, extended by zero to $E^+$
\begin{equation}\label{eq:onL}
  \mathsf{F}(\overline{\mathbb Q_l}[C](C/2))_L\simeq (\overline{\mathbb Q_l})_{L^\perp}[\dim E^+-C](\frac{\dim E^+-C}{2})
\end{equation}

\subsection{Perverse sheaves and permutation representation}

Let $V_i=\oplus_{j=1}^LW_j(i), F_j(i)=\bigoplus_{p\le j}W_p(i)$, each $W_j(i)$ can be identified with $F_j(i)/F_{j-1}(i)$. The condition of $T$ forces 
\[
  T_iW_p(i)\subseteq F_{p-1}(i-1)=\bigoplus_{q<p}W_q(i-1).
\] Let $T_{pq}(i):W_p(i)\rightarrow W_q(i-1)$, then arrow map $T_i$ is formed by these blocks.  Therefore $T_{pq}(i)$ can be nonzero only when $q<p.$ The reverse map $S_i:V_{i-1}\rightarrow V_i$, has the corresponding blocks 
\[
  S_{qp}(i):W_q(i-1)\rightarrow W_p(i)
\] The condition 
\[
  \sum_i\tr(T_iS_i)=\sum_i\sum_{q<p}\tr(T_{pq}(i)S_{qp}(i))=0 \quad \forall {T\in E^+}
\] shows that $S_{qp}(i)=0$ whenever $q<p$. So we have $S_iW_q(i-1)\subseteq \bigoplus_{p\le q}W_p(i)=F_{q}(i).$ For any $j$, by summing over all $p\le j$ we have 
\[
  S_iF_j(i-1)\subseteq F_{j}(i)
\]
Let 
\[ 
  \chi^{wk}=\{(S,F_\bullet)\in E^-\times \mathcal{B}: S_iF_j(i-1)\subseteq F_{j}(i) \text{ for all $i,j$}\}
\]
Similarly to $\chi$, we have
\begin{align*}
  \mathcal B \overset{\tau^{wk}}{\longleftarrow}&\chi^{wk}  \overset{\pi^{wk}}{\longrightarrow} E^- \\ F_\bullet\longleftarrow (S,&F_\bullet) \longrightarrow S
\end{align*}
Recall \ref{eq:chi} the definition of $\chi$, considered as a vector bundle over $\mathcal B$, at a fixed flag $F_\bullet$, 
\[
  \tau^{-1}(F_\bullet) =\{T: T_iF_j(i)\subseteq F_{j-1}(i-1)\}=L_{F_\bullet}
\]
Similarly for $\chi^{wk}$
\[
  (\tau^{wk})^{-1}(F_\bullet)=\{S:S_iF_j(i-1)\subseteq F_j(i)\}=L_{F_\bullet}^\perp
\]
So we can consider $\chi$ and $\chi^{wk}$ as 
\begin{align*}
  \chi & =\{(T,F_\bullet): F_\bullet\in \mathcal B, T\in L_{F_\bullet}\}. \\
  \chi^{wk} & =\{(S,F_\bullet): F_\bullet \in \mathcal B, S\in L_{F_\bullet}^\perp\}.
\end{align*}
  
Let \begin{align*}
  i_+:\chi\hookrightarrow E^+\times \mathcal B, \quad i_-:\chi^{wk}\hookrightarrow E^-\times \mathcal B \\
  p_1: E^+\times \mathcal B\rightarrow E^+, \quad p_2:E^-\times \mathcal B\rightarrow E^-
\end{align*}
Then $\pi=p_1\circ i_+$ and $\pi^{wk}=p_2\circ i_-$.
Consequently, define
\begin{equation}\label{eq:defK^{wt}}
K^{\operatorname{wt}}=K(\frac{\dim \chi}{2})=(\pi)_!(\overline{\mathbb Q_l})_\chi[\dim \chi](\frac{\dim \chi}{2})
\end{equation} 
Also define
\[
  \operatorname{IC}_X^{\operatorname{wt}} = \operatorname{IC}_X(\dim O_X/2)
\]
then by equation \eqref{eq:onL}
\begin{equation} \label{eq:FK^{wt}}
  \mathsf{F}(K^{\operatorname{wt}})= (\pi^{wk})_!(\overline{\mathbb Q}_l)_{\chi^{wk}}[B-C+\dim E^+](\frac{B-C+\dim E^+}{2})
\end{equation}

Let $U\subset E^-$ be the open locus where every $S_i$ is invertible, put $j:U\hookrightarrow E^-$ and 
\[
   \mathsf{R} = j^\ast \mathsf{F}
\]

\begin{Prop}\label{prop:uniform-restriction}
  For a fixed $j$, if $a_j(i)$ is not the same for any $i$, then $\mathsf{R}(K^{wt})=0$. If $a_j=r_j\delta$ for all $j$, and $\sum_j r_j =r$, then 
\[
  \mathsf{R}(K^{wt})\simeq \mathscr {P}(M) \text{ where } M=\Ind_{\mathcal S_{r_1}\times\dots\times \mathcal S_{r_L}}^{\mathcal S_r} \mathbf{1}
\]  
$\mathscr{P}(M)$ is the perverse intermediate extension on $U$ of the local system associated with $M$ on the $U^{rs}$, the regular-semisimple monodromy locus. 
\end{Prop}

\begin{proof}
We have 
\[
  V_0\overset{S_1}{\rightarrow} V_1 \overset{S_2}{\rightarrow} V_2\overset{S_3}{\rightarrow}\dots \overset{S_{n-1}}{\rightarrow} V_{n-1}\overset{S_0}{\rightarrow} V_0
\]
$C_0(S)=S_0S_{n-1}\dots S_1: V_0\rightarrow V_0$ is called the cycle monodromy matrix. 
Let 
\[
  U=\{S=(S_i)\in E^-: S_i:V_{i-1}\rightarrow V_i \text{ is invertible for every $i$}.\}
\] 
Because $S_iF_j(i-1)\subseteq F_j(i)$, and each $S_i$ is invertible. Then  
\[
  \dim F_j(i-1)\le \dim F_j(i)
\] 
Going around the cycle forces  
\[
  \dim F_j(0)\le \dim F_j(1)\le \dots \le \dim F_j(n-1)\le \dim F_j(0)
\]
so 
\[
  \dim F_j(i-1)=\dim F_j(i) \text{ and } S_iF_j(i-1)=F_j(i).
\] $a_j(i) = \dim F_j(i)-\dim F_{j-1}(i)=c_j-c_{j-1}$ is the same for all $i$. So if $a_j\neq r_j\delta,$ then the inverse image of $U$ in $\chi^{wk}$ is empty. Then by the definition of $\mathsf{F}$ and definition of $\mathsf{R}$, we have $\mathsf{R}(K^{\operatorname{wt}})=0$ from equation \eqref{eq:FK^{wt}}.

For $a_j=r_j\delta$, $\sum_jr_j=r$. Also because $a_j=r_j\delta$, $S_iF_j(i-1)=F_j(i)$, and $S_iS_{i-1}\dots S_1:V_0\rightarrow V_i$, we have $S_iS_{i-1}\dots S_1F_j(0)=F_j(i)$ for all $i$. So $C_0F_j(0)=F_j(0)$ for every $j$. Now if we choose a $F_\bullet(0)$ for $V_0$ that is invariant under $C_0$, we will fix a unique cyclic-quiver flag. For $(S_0,\dots, S_{n-1})$, we have $S_0=C_0(S_{n-1}\dots S_1)^{-1}$, so we have that $U\cong \GL_r^{n-1}\times \GL_r.$ Clearly $\dim U=\dim E^+.$ 

Define 
\[
  \tilde{G}_{(a_j)}=\{(C,H): C\in GL_r, H \text{ is a partial flag of type $(a_j)$, $CH_j=H_j$}\}
\]so we have $\dim(H_j/H_{j-1})=r_j$. 
The map $\operatorname{pr}:\tilde{G}_{(a_j)}\rightarrow GL_r, (C,H)\mapsto C$ is a partial Grothendieck-Springer map. A Grothendieck-Springer map is small \cite[Section 3.1]{deCataldo}, and smallness is preserved by product, so \[\operatorname{id}\times \operatorname{pr}: GL_r^{n-1}\times \tilde{G}_{(a_j)}\rightarrow GL_r^{n-1}\times GL_r\] is also small. By the following diagram
\[
\begin{array}{ccc}
    \chi^{wk}|_U & \overset{\sim}{\longrightarrow} & \GL^{n-1}_r\times\tilde{G}_{(a_j)} \\
    \pi^{wk}\downarrow && \downarrow{\operatorname{id}\times \operatorname{pr}} \\
    U & \overset{\sim}{\longrightarrow} & \GL_r^{n-1}\times GL_r
\end{array}
\]
where $\chi^{wk}|_U \overset{\sim}{\longrightarrow} \GL^{n-1}_r\times\tilde{G}_{(a_j)},\, (S,F)\mapsto (S_1,\dots, S_{n-1},C_0,F(0))$. So $\pi^{wk}_U$ is also small.

Starting at $\dim V_0=r$, define
\[
  U^{rs}=\{S\in U: C_0(S) \text{ has $r$ distinct eigenvalues.} \}
\] This is the regular-semisimple monodromy locus we are referring. Ordering these eigenspaces gives a covering  $\tilde{U}^{rs}\rightarrow U^{rs}$ with $r!$ possible orderings over each point $S\in U^{rs}$, so it is a finite covering. Let symmetric group $\mathcal S_r$ acting by permutating the ordering. A representation $M$ of $\mathcal S_r$ defines an associated local system $\mathcal L_M$ on $U^{rs}$. In more details, if $(r_1,\dots,r_L)$ is a composition of $r$, set $M=\operatorname{Ind_{\mathcal S_{r_1}\times\dots\times \mathcal S_{r_L}}^{\mathcal S_r}}\mathbf 1$, then $M=\overline{\mathbb{Q}_l}[\mathcal S_r/(\mathcal S_{r_1}\times\dots\times\mathcal S_{r_L})]$. So $\mathcal L_M=(\pi^{wk}_{U^{rs}})_\ast\overline{\mathbb{Q}_l}$. We have $B=C$ because $a_j=r_j\delta$. By equation \eqref{eq:FK^{wt}}
\begin{align*}
  \mathsf{R}(K^{\operatorname{wt}}) & = j^\ast(\pi^{wk})_!(\overline{\mathbb Q}_l)_{\chi^{wk}}[\dim E^+](\frac{\dim E^+}{2})\\ 
  & =(\pi^{wk}_U)_!(\overline{\mathbb Q}_l)_{\chi^{wk}_U}[\dim E^+](\frac{\dim E^+}{2})
\end{align*}
Writing $k:U^{rs}\hookrightarrow U$. The standard small-map theorem identifies the normalized pushforward with the intermediate extension of local system on the finite-cover locus. \cite[Proposition 2.10 (ii)]{Juteau}
\[
   (\pi^{wk}_U)_!(\overline{\mathbb Q}_l)_{\chi^{wk}_U}[\dim E^+](\frac{\dim E^+}{2}) = k_{!*}k^*(\pi^{wk}_U)_!(\overline{\mathbb Q}_l)_{\chi^{wk}_U}[\dim E^+](\frac{\dim E^+}{2})
\]
Because
\[
  k^*(\pi^{wk}_U)_!(\overline{\mathbb Q}_l)_{\chi^{wk}_U}[\dim E^+](\frac{\dim E^+}{2}) = (\pi^{wk}_{U^{rs}})_\ast\overline{\mathbb Q_l}[\dim E^+](\frac{\dim E^+}{2})
\]
and 
\[
  (\pi^{wk}_{U^{rs}})_\ast\overline{\mathbb Q_l}=\mathcal L_M
\]
So, 
\[
  \mathsf{R}(K^{\operatorname{wt}})=k_{!*}\mathcal L_M[\dim E^+](\frac{\dim E^+}{2}).
\]
\end{proof}
 
\section{The geometric kernel and periodic multiplicities}

\begin{Thm}
  For $X$ of dimension $r\delta$,
\begin{equation}\label{eq: periodicmultiplicities}
  \mathsf{R}(\operatorname{IC_X^{wt}})=0, \quad \text{if $X$ is not completely periodic,}
\end{equation}
\begin{equation}
  \mathsf{R}(\operatorname{IC_{\ovr{\lambda}}^{wt}})\cong \mathscr{P}(S^{\lambda'}), \qquad \text{$\lambda \vdash r$}
\end{equation}
where $S^\lambda$ is the irreducible Specht representation of $\mathcal S_r$ and $\lambda'$ is conjugate of $\lambda$.
\end{Thm}

\begin{proof}

  Suppose $a(X) = (a_j)$.  Recall proposition \ref{prop:socle-resolution}, there exist a resolution $\pi: \chi\rightarrow \overline{O_X}$. By equation \eqref{eq:K} and equation \eqref{eq:defK^{wt}} 
  $$
     K_X^{\operatorname{wt}} = (\pi)_!(\overline{\mathbb Q}_l)_\chi[\dim \chi](\frac{\dim \chi}{2})
  $$  
  If $X$ is not completely periodic, equation \eqref{eq:uniform-iff} says $a_j\neq r_j\delta$, so by proposition \ref{prop:uniform-restriction}, $\mathsf{R}(K_X^{\operatorname{wt}})=0$. By \eqref{eq:socle-summand}, $\operatorname{IC}_X$ is a direct summand of $K_X$, its image is consequently a direct summand of the zero object, so has to be zero.

  When $X$ is completely periodic, its associated complex $K_X^{\operatorname{wt}}$ can be decomposed as equations \eqref{eq:socle-summand}
  \[
    K_X^{\operatorname{wt}}=\operatorname{IC}_X^{\operatorname{wt}}\oplus\bigoplus K'_X
  \]
  Applying $\mathsf{R}$ preserves direct sum decomposition 

  \[
  \mathsf{R}(K_X^{\operatorname{wt}})\simeq \mathsf{R}(\operatorname{IC}_X^{\operatorname{wt}})\oplus\bigoplus\mathsf{R}(K'_X)
  \]
  Fourier transform preserves simple perverse sheaves. Since $U$ is an open set of $E^{-}$, so restricting a simple perverse sheaf to $U$ gives $0$ or a simple perverse sheaf. When $\mathsf{R}(\operatorname{IC}_X^{\operatorname{wt}})\neq 0$, it is simple. So
  \begin{equation}\label{eq:multiplicitiesofICinK}
    \mathsf{R}(K_X^{\operatorname{wt}})  \simeq \bigoplus_{Y,t} \mathsf{R}(\operatorname{IC_Y^{\operatorname{wt}}})[t]^{\oplus m_{Y,t}} 
  \end{equation}
  Meanwhile, by proposition \ref{prop:uniform-restriction}, we have when $X$ is completely periodic, 
  \[
  \mathsf{R}(K_X^{\operatorname{wt}})\simeq \mathscr{P}(M)
  \]
  Decompose permutation representation $M$ into irreducible Specht representations:
  \[
    M = \bigoplus_{\mu \vdash r} (S_\mu)^{\oplus t_{\mu}}
  \]
  Then
  \[
    \mathscr{P}(M) = \bigoplus_{\mu\vdash r} \mathscr{P}(S_\mu)^{\oplus t_{\mu}}
  \]
  Then the above decomposition says that every nonzero completely periodic image $\mathsf{R}(\operatorname{IC}_X^{\operatorname{wt}})[t]$ is one of $\mathscr{P}(S_\mu)$. 

  To prove that all completely periodic images are nonzero and distinct, consider 
  the the flag has type $(\delta,\dots,\delta)$, by proposition \ref{prop:uniform-restriction}, let 
  $$
  M^{(1^r)} = \operatorname{Ind}_{\mathcal S_1\times\dots\times \mathcal S_1}^{\mathcal S_r}\mathbf{1} = \overline{\mathbb Q}_l[\mathcal S_r]=\bigoplus_{\mu\vdash r}(S_\mu)^{\oplus t_\mu}, \, t_\mu = \dim S_\mu>0, \forall \mu\vdash r
  $$
  \begin{align}
    \mathsf{R}(K_{(1^r)}^{\operatorname{wt}}) \simeq \mathscr{P}(M^{(1^r)}) \simeq \bigoplus_{\mu\vdash r}\mathscr{P}(S_\mu)^{\bigoplus t_{\mu}}
  \end{align}
  
  Apply \eqref{eq:multiplicitiesofICinK} to flag of type $(\delta,\dots,\delta)$, because the left hand side is perverse, so each $t=0$. Because equation \eqref{eq: periodicmultiplicities}, we have that every nonzero $\operatorname{IC}^{\operatorname{wt}}_X$ in equation \eqref{eq:multiplicitiesofICinK} is completely periodic. If $p(r)$ be the cardinality of partitions of $r$, there are exactly $p(r)$ many completely periodic $\operatorname{IC}_X^{\operatorname{wt}}$. all $p(r)$ distinct Specht $\operatorname{IC}$ targets occur,
   and at most $p(r)$ periodic simple $\operatorname{IC}$s can supply them; each has at most one simple image. Combining all above, we have when $X$ is completely periodic, $\mathsf{R}(\operatorname{IC}^{\operatorname{wt}}_X)\simeq \mathscr{P}(S^\mu)$ for some $\mu\vdash r$.
  This gives a bijection
\[
  \theta:\{\ovr{\lambda}:\lambda\vdash r\}\rightarrow \{\mu:\mu\vdash r\}, \qquad \mathsf{R}(\operatorname{IC}_{\ovr{\lambda}}^{\operatorname{wt}})\simeq \mathscr{P}(S^{\theta(\ovr{\lambda})})
\]

Let $\lambda'$ be the conjugate of $\lambda$, i.e. $\lambda_i'=\#\{k:\lambda_k\ge i \}$. We now are going to determine that this $\theta(\ovr{\lambda})=\lambda'$. For a general $\lambda$, its socle-resolution has type $\lambda'$, so 
\[
  \mathsf{R}(\operatorname{IC_{\ovr{\lambda}}^{wt}}) \text{ is a direct summand of } \mathscr{P}(M^{\lambda'})
\]
Young's rule says that $M^{\lambda'}$ only contains Specht modules with types $\ge\lambda'$, thus $\theta(\ovr{\lambda})\ge \lambda'$. We proceed by induction on dominance order, $\theta(\ovr{(1^r)})\ge (1^r)'=(r)$, and $(r)$ is the highest order, so $\theta(\ovr{(1^r)})=(r)$. Suppose by induction that for any $\nu<\lambda$, $\theta(\ovr{\nu})=\nu'$. If $\theta(\ovr{\lambda})>\lambda'$, then $\theta(\ovr{\lambda})'<(\lambda')'=\lambda$. So $\theta(\theta(\ovr{\lambda})')=(\theta(\ovr{\lambda})')'=\theta(\ovr{\lambda})$. Because $\theta$ is bijective, so $\ovr{\lambda}=\theta(\ovr{\lambda})'$ i.e. $\theta(\ovr{\lambda})=\lambda'.$ So 
\[
  \mathsf{R}(\operatorname{IC_{\ovr{\lambda}}^{wt}})=\mathscr{P}(S^{\lambda'})
\]
Consequently,
\[
  \mathsf{R}(\operatorname{IC_{\ovr{\lambda}}}) = \mathscr{P}(S^{\lambda'})(-\frac{\dim O_{\ovr{\lambda}}}{2})
\]
\end{proof}

\begin{Cor}\label{cor:K}
  Let $\mathbf K_{\mu,k}$ denote the Kostka number, let $a=(a_j)$ where $a_j=\alpha_j\delta$ be the type of the flag. For any composition $\alpha$ of $r$, decompose
 \begin{equation}\label{eq:Kdecomposition}
    K_{a}^{\operatorname{wt}}\simeq \bigoplus_{X,k}\operatorname{IC_X^{wt}}[k]\otimes V_{a,X,k}
 \end{equation}
  Then for $X$ being completely periodic with type $\ovr{\mu}$
  \[ \dim V_{a,\ovr{\mu},k} =
  \begin{cases}
    0 , & \quad k\neq 0  \\
    \mathbf K_{\mu', a}, & \quad k=0, 
  \end{cases}
  \]
  Similarly, 
  \[
    K_a = \bigoplus_{X,k}\operatorname{IC_X}[k]\otimes V_{a,X,k}
  \]
  where,
  \[ \dim V_{a,\ovr{\mu},k} =
  \begin{cases}
    0 , & \quad k\neq 0  \\
    \mathbf K_{\mu',a}, & \quad k=0, 
  \end{cases}
  \]
\end{Cor}
  \begin{proof}
    Applying $\mathsf{R}$ on both sides of equation \eqref{eq:Kdecomposition}, recall that $\mathsf{R}(K^{\operatorname{wt}}) = \mathscr P(M)$ by proposition \ref{prop:uniform-restriction}, so
    \[
      \mathscr{P}(M) = \bigoplus_{\mu,k}\mathscr{P}(S^{\mu'})[k]\otimes V_{a,\ovr{\mu},k}
    \]
    Recall $\mathscr{P}(M)$ in proposition \ref{prop:uniform-restriction}, $\mathscr{P}(M)$ is a perverse sheaf, so it is concentrated on perverse degree $0$. There is no cancellation between each direct summands, so $V_{a,\ovr{\mu},k}=0, (k\neq 0).$ For degree zero case, $\dim V_{a,\ovr{\mu},0}$ is the coefficient of $S^{\mu'}$ in $M= \operatorname{Ind}^{\mathcal S_r}_{\mathcal S_{r_1},\dots, \mathcal S_{r_L}}\mathbf 1$, which is the Kostka number $\mathbf K_{\mu', a}$. The case for $\mathsf{R}(K)$ is the same idea.
  \end{proof}

\section{Proof of conjecture 19}
\begin{Thm}\label{thm:conjecture19}
  For Hall algebra of nilpotent cyclic quiver representations, denote \cite[section 3.5]{VaragnoloVasserot}
  \[
     b_\mathbf{m} = \sum_{i,n}v^{-i+\dim O_\mathbf m-\dim O_n}\dim H^i_{O_n}(\operatorname{IC_{O_\mathbf{m}}})v^{\dim O_n}\mathbf 1_{O_n}
  \]
  Then $\operatorname{pr}_{Z_n}(b_{\ovr{\lambda}})=\Phi_n(s_\lambda)$, $b_{\ovr{\lambda}}^*=\Phi_n(S_\lambda)$.
\end{Thm}
\begin{proof}
   Let $L=\ell(\lambda')$, and for $\sigma\in \mathcal S_L$, let $\alpha_i^\sigma=\lambda'_i-i+\sigma(i)$. Recall $E_a=q^{n \binom{a}{2}} u_{A_a}$ where $u_{A_a}=\bigoplus_{i\in \Z/n\Z}S_i^{a_i}$. Define 
  \begin{equation}
    W_\lambda = \sum_{\sigma\in S_L}(-1)^{l(\sigma)}E_{\alpha_L^\sigma}\dots E_{\alpha_1^\sigma}, \quad E_0=1, E_{<0}=0.
  \end{equation}
  $W_\lambda$ is in Hall algebra, and since Hall algebra is not commutative in general, so the order is fixed. We have by \cite[Proposition 2.1, 2.4]{Schiffmann1}, \cite[Theorem 17]{Hubery2}
  \[
    \operatorname{pr_{Z_n}}(W_\lambda)=\Phi_n(\det(e_{\lambda'_i-i+j}))=\Phi_n(s_\lambda)
  \]
  On the other hand, corollary \ref{cor:K}, proposition \ref{prop:Kinproduct} give that 
  \begin{equation}
     \sum_{X,k}v^{-k}\dim V_{\alpha,X,k}b_X=\gamma_{r\delta}(K_\alpha)=E_{\alpha_L}\dots E_{\alpha_1}
  \end{equation}
  where $K_\alpha = K_{\alpha_1\delta,\dots,\alpha_L\delta}$. Therefore we have 
  \begin{equation}
    [b_{\ovr{\mu}}](E_{\alpha_L}\dots E_{\alpha_1})=\sum_kv^{-k}\dim V_{\alpha,\ovr{\mu},k}
  \end{equation}
  By the proof of corollary \ref{cor:K}, we know $\dim V_{\alpha,\ovr{\mu},0}$ is the only nonzero, and it is exactly $\mathbf K_{\mu',\alpha}$. So
  \begin{align}
    [b_{\ovr{\mu}}](W_\lambda) 
    & = [b_{\ovr{\mu}}](\sum_{\sigma\in S_L}(-1)^{l(\sigma)}E_{\alpha_L^\sigma}\dots E_{\alpha_1^\sigma})\\
    & = \sum_{\sigma\in S_L}(-1)^{l(\sigma)}\dim V_{\alpha^\sigma,\ovr{\mu},0}\\
    & = \sum_{\sigma\in S_L}(-1)^{l(\sigma)}\mathbf K_{\mu', \alpha^\sigma}
  \end{align}
  Recall the definition of Kostka number 
  \[
    h_{\alpha_1}\dots h_{\alpha_L}=\sum_{\rho\vdash r}\mathbf K_{\rho, \alpha}s_\rho
  \]
  so $\mathbf K_{\rho,\alpha}=[s_\rho]h_{\alpha_1}\dots h_{\alpha_L}$, then 
  \begin{align}
    \sum_{\sigma\in S_L}(-1)^{l(\sigma)}\mathbf K_{\mu', \alpha^\sigma} 
    & = [s_{\mu'}]\sum_{\sigma\in S_L}(-1)^{l(\sigma)}h_{\alpha_1^\sigma}\dots h_{\alpha_L^\sigma}\\
    & = [s_{\mu'}]\sum_{\sigma\in S_L}(-1)^{l(\sigma)}\prod_{i=1}^{L}h_{\lambda'_i-i+\sigma(i)}\\
    & = [s_{\mu'}]\det(h_{\lambda'_i-i+j})
  \end{align}
  with the usual convention that $h_0=1$ and $h_{<0}=0$. Because 
  \[
    \det(h_{\lambda'_i-i+j})=s_{\lambda'}
  \]
  So $[s_{\mu'}]\det(h_{\lambda'_i-i+j})=[s_{\mu'}]s_{\lambda'}=\delta_{\lambda,\mu}$. Therefore
  \[
    [b_{\ovr{\mu}}](W_\lambda)=\delta_{\lambda,\mu}
  \] i.e. the only completely periodic part of $W_\lambda$ is $b_{\ovr{\lambda}}$. So
  \[
   \operatorname{pr_{Z_n}}(W_\lambda)=\operatorname{pr_{Z_n}}(b_{\ovr{\lambda}})=\Phi_n(s_\lambda)
  \]
  proved the conjecture 19.
\end{proof}

\begin{Cor}
  With usual convention $x_0=1, x_{<0}=0$,
  \[
    b_{\ovr{\lambda}}^*=\det(x_{\lambda_i-i+j})_{1\le i,j\le l(\lambda)}
  \]
 In particular, $b_{\ovr{(r)}}^*=x_r$.
\end{Cor}
\begin{proof}
 Because
 \[
   S_\lambda(t)=\det(c_{\lambda_i-i+j}(t))_{1\le i,j\le l(\lambda)}
 \]
 And by the above theorem \ref{thm:conjecture19}, we have
 \[
    b_{\ovr{\lambda}}^*=\det(x_{\lambda_i-i+j})_{1\le i,j\le l(\lambda)}
 \]
 In particular, when $\lambda = (r)$, we have $b_{\ovr{(r)}}^*=x_r$.
\end{proof}

\section{Inverse $\cyclic$ Kazhdan-Lusztig polynomials of completely periodic type}

We use the canonical and dual canonical bases to compute inverse IC
entries for completely periodic type. Recall conventions we used before
$q=v^2$, for a dimension vector $\mathbf d$ put
\[
 \begin{gathered}
  g=g(\mathbf d)=\sum_i d_i^2,\quad 
 h(X)=\dim\End(X),\quad d_X=\dim O_X=g(\mathbf d)-h(X).\\
 a_X(q)=|\Aut(X)(\mathbb F_q)|
 \end{gathered}
\]

Recall that $\operatorname{IC}_X$ is perverse-normalized:
$\operatorname{IC}_X|_{O_X}=\Q_{O_X}[d_X]$.
The corresponding intersection complex normalized in degree zero on the open
orbit is
\[
 \operatorname{IC}_X^0=\operatorname{IC}_X[-d_X].
\]
Following the IC-polynomial convention of \cite[Section~1]{He},
define, for $y\in O_Y$,
\begin{equation}\label{eq:IC-polynomial-perverse}
 P_{Y,X}(q)
 =\sum_{i\geq0}
       \dim H^{2i-d_X}\bigl((\operatorname{IC}_X)_y\bigr)q^i
 =\sum_{i\geq0}
       \dim H^{2i}\bigl((\operatorname{IC}_X^0)_y\bigr)q^i.
\end{equation}
The complex $\operatorname{IC}_X^0$ has no odd stalk cohomology.
Equivalently, the nonzero stalk degrees $j$ of
$\operatorname{IC}_X$ satisfy $j+d_X\in2\Z$.
In particular, $P_{X,X}=1$, and $P_{Y,X}=0$ unless
$O_Y\subseteq\overline{O_X}$.
The same dimensions in \eqref{eq:IC-polynomial-perverse} may be
computed using $\operatorname{IC}_X^{\operatorname{wt}}$, since
Tate twists do not change stalk dimensions.

Proposition~\ref{prop:Kinproduct} and \eqref{eq:gamma} give
\[
 b_X=v^{g-|\mathbf d|}\sum_Y
       \left(\sum_{j\in\Z}
             \dim H^j\bigl((\operatorname{IC}_X)_y\bigr)v^j\right)u_Y,
 \qquad y\in O_Y.
\]
The shift in \eqref{eq:IC-polynomial-perverse} implies
\[
 \sum_{j\in\Z}\dim H^j\bigl((\operatorname{IC}_X)_y\bigr)v^j
   =v^{-d_X}P_{Y,X}(q).
\]
Consequently,
\begin{equation}\label{eq:canonical-IC-expansion}
 \begin{aligned}
 b_X
   &=v^{g-|\mathbf d|-d_X}\sum_Y P_{Y,X}(q)u_Y\\
   &=v^{h(X)-|\mathbf d|}\sum_Y P_{Y,X}(q)u_Y\\
   &=\sum_Y v^{d_Y-d_X}P_{Y,X}(q)\widetilde u_Y.
 \end{aligned}
\end{equation}
This agrees with the normalization in \eqref{eq:normal}.

Let $Q(q)=P(q)^{-1}$, so that
\begin{equation}\label{eq:inverse-IC-definition}
 \sum_Y Q_{Z,Y}(q)P_{Y,X}(q)=\delta_{Z,X}.
\end{equation}
The matrix is indexed by all nilpotent orbits of dimension
$\mathbf d$, including the nonperiodic ones.
Using
$\langle u_Y,u_W\rangle=\delta_{YW}q^{|\mathbf d|}/a_Y(q)$,
equations \eqref{eq:canonical-IC-expansion} and
\eqref{eq:inverse-IC-definition} give
\begin{equation}\label{eq:dual-IC-expansion}
 b_Z^*
   =v^{|\mathbf d|-h(Z)}
       \sum_Y Q_{Z,Y}(q)\frac{a_Y(q)}{q^{|\mathbf d|}}u_Y.
\end{equation}
Indeed, pairing the right side with $b_X$ gives
$v^{h(X)-h(Z)}\sum_YQ_{Z,Y}P_{Y,X}=\delta_{Z,X}$.
Thus
\begin{equation}\label{eq:inverse-IC-coefficient}
 Q_{Z,Y}(q)=\frac{v^{h(Z)+|\mathbf d|}}{a_Y(q)}[u_Y]b_Z^*.
\end{equation}

Now let $\mathbf d=r\delta$, $|\lambda|=r$, and put
\[
 \mathfrak n(\lambda)=\sum_{j\geq1}(j-1)\lambda_j,\qquad
 \Delta_\lambda
   =\det(x_{\lambda_i-i+j})_{1\leq i,j\leq\ell(\lambda)}.
\]
The Hom formula gives
\[
 h(M_{\ovr{\lambda}})
   =n\sum_j(\lambda'_j)^2
   =n\bigl(r+2\mathfrak n(\lambda)\bigr).
\]
Since $\Delta_\lambda=b_{\ovr{\lambda}}^*$ by
Theorem~\ref{thm:conjecture19}, \eqref{eq:inverse-IC-coefficient}
becomes
\begin{equation}\label{eq:periodic-inverse-IC-coefficient}
 Q_{\ovr{\lambda},Y}(q)
   =\frac{q^{n(r+\mathfrak n(\lambda))}}{a_Y(q)}
        [u_Y]\Delta_\lambda.
\end{equation}

We next express the determinant coefficient as a weighted flag count.
For $a>0$ and $\dim M=a\delta$, Hubery's formula
\eqref{eq:x_r} gives
\[
 [u_M]x_a=
 \begin{cases}
 (-1)^{na+h(M)}q^{-na}a_M(q),
       &\soc(M)\text{ is square-free},\\
 0,&\text{otherwise}.
 \end{cases}
\]
Set $L=\ell(\lambda)$ and
$\alpha_i^\sigma=\lambda_i-i+\sigma(i)$ for
$\sigma\in\mathcal S_L$. If some $\alpha_i^\sigma<0$, the
corresponding determinant term is zero.
For a nonnegative sequence $\alpha=(\alpha_1,\ldots,\alpha_L)$
with sum $r$, let
$\mathcal F_\alpha^{\mathrm{ssoc}}(Y)$ be the variety of flags
of subrepresentations
\[
 0=F_0\subseteq F_1\subseteq\cdots\subseteq F_L=Y
\]
such that every quotient $Q_i=F_i/F_{i-1}$ has dimension
$\alpha_i\delta$ and square-free socle.
These quotients need not be semisimple.
When $\alpha_i=0$, the corresponding flag step is repeated;
we use $h(0)=0$ and $a_0(q)=1$.
Define the weighted sum
\[
 \mathsf W_\alpha(Y;q)
   =\sum_{F_\bullet\in
              \mathcal F_\alpha^{\mathrm{ssoc}}(Y)(\mathbb F_q)}
          (-1)^{\sum_i h(Q_i)}\prod_i a_{Q_i}(q).
\]
At prime powers this is a finite-field count with the displayed
weights; grouping flags by quotient types and using Hall
polynomials gives its generic polynomial.
Since $\langle a\delta,b\delta\rangle=0$, the products involved
have no Euler twist. Expanding the determinant gives
\begin{equation}\label{eq:determinant-weighted-flags}
 [u_Y]\Delta_\lambda
   =(-1)^{nr}q^{-nr}
       \sum_{\substack{\sigma\in\mathcal S_L\\
                        \alpha_i^\sigma\geq0\ \forall i}}
             (-1)^{\ell(\sigma)}
             \mathsf W_{\alpha^\sigma}(Y;q).
\end{equation}
The rightmost Hall factor gives the bottom quotient of a flag.
We may reverse the factors in each determinant term because
the $x_a$ are central. Combining
\eqref{eq:periodic-inverse-IC-coefficient} and
\eqref{eq:determinant-weighted-flags} yields
\begin{equation}\label{eq:inverse-IC-weighted-flags}
 Q_{\ovr{\lambda},Y}(q)
   =\frac{(-1)^{nr}q^{n\mathfrak n(\lambda)}}{a_Y(q)}
       \sum_{\substack{\sigma\in\mathcal S_L\\
                        \alpha_i^\sigma\geq0\ \forall i}}
             (-1)^{\ell(\sigma)}
             \mathsf W_{\alpha^\sigma}(Y;q).
\end{equation}

For $\lambda=(r)$, the one-row identity
$b_{\ovr{(r)}}^*=x_r$ gives
\[
 Q_{\ovr{(r)},Y}(q)=
 \begin{cases}
  (-1)^{nr+h(Y)},&\soc(Y)\text{ is square-free},\\
  0,&\text{otherwise}.
 \end{cases}
\]
In particular, $h(M_r)=nr$ gives
$Q_{\ovr{(r)},M_r}=1$, as required on the diagonal.

\begin{Prop}\label{prop:indecomposable-inverse-IC}
Let $Y=I_{[i;nr]}$ and $\lambda\vdash r$, with $r\geq1$.
Then
\[
 Q_{\ovr{\lambda},Y}(q)=
 \begin{cases}
 (-1)^{(n+1)r+b}q^{n\binom{b+1}{2}-b},
    &\lambda=(r-b,1^b),\quad 0\leq b\leq r-1,\\
 0,&\lambda\text{ is not a hook}.
 \end{cases}
\]
\end{Prop}
\begin{proof}
Put $\beta=(-1)^{n+1}q^{-(n-1)}$ and $c=1-q^{-1}$.
For a length-$na$ indecomposable with $a>0$,
$h(I_{[i;na]})=a$ and $a_{I_{[i;na]}}(q)=q^a c$.
The generator coefficient is therefore $\beta^a c$.
The module $Y$ is uniserial, so a flag with prescribed quotient
lengths is unique. In particular, for balanced quotient dimensions
$\alpha_j\delta$ its nonzero quotients are indecomposables of
length $n\alpha_j$.
It follows that
\[
 [u_Y]\Delta_\lambda
   =\beta^r\det(c_{\lambda_i-i+j})_{1\leq i,j\leq\ell(\lambda)},
 \qquad
 c_m=
 \begin{cases}
  0,&m<0,\\
  1,&m=0,\\
  c,&m>0.
 \end{cases}
\]
If $\lambda_2\geq2$, the first two rows of this determinant
are identical, so it vanishes.
For a hook $\lambda=(r-b,1^b)$, subtracting the penultimate
column from the last column reduces the determinant recursively
by a factor $c-1=-q^{-1}$. Its value is therefore
$c(-q^{-1})^b$.
Finally, $a_Y(q)=q^r c$ and
$\mathfrak n(\lambda)=\binom{b+1}{2}$ for this hook.
Substitution into \eqref{eq:periodic-inverse-IC-coefficient}
proves the formula.
\end{proof}

\section{An algebraic proof of conjecture 19}

In this section, we will give a proof of conjecture 19 by purely algebraic method.

Expression $O(v^{-1})$ stands for fomal series containing only negative powers, all matrices in a fixed dimension vector are finite.
\begin{Lem}\label{lem:p_lambda}
  In a fixed dimension vector the canonical-basis Gram matrix is $I+O(v^{-1})$. In dimension $r\delta$, the projected vectors
    $\{\operatorname{pr_Z}(b_{\ovr{\lambda}}), \, |\lambda|=r\}$
  also have Gram matrix $I+O(v^{-1}).$
\end{Lem}
\begin{proof}
  $\Aut(X)$ is an open subset of $\End(X)$, so $|\Aut(X)(q)|$ is monic of degree $\dim \End(M)$. So 
  \[
    \langle \widetilde{u}_M, \widetilde{u}_M\rangle = \frac{q^{\dim \End(M)}}{|Aut(M)(q)|} = 1+O(v^{-2})
  \] 
  Distinct PBW vectors are orthogonal. The canonical-to-PBW transition matrix is $I+O(v^{-1})$, so if canonical-basis Gram matrix is set as $G$, then
  \begin{equation}
    G = I+O(v^{-1})
  \end{equation} Splitting canonical basis into completely periodic type, denoted as $P$ and others, denoted as $N$. Denote $G_{\alpha\beta}=\langle b_\alpha, b_\beta\rangle$, so we have the Gram matrix $G$ of canonical bases has block form
  \begin{equation}
    G=
     \begin{pmatrix}
        G_{PP}&G_{PN}\\
        G_{NP}&G_{NN}
     \end{pmatrix}
    \end{equation}
  So $G_{PP} = I_P+O(v^{-1}), G_{NN}=I_N+O(v^{-1}), G_{NP}=O(v^{-1}), G_{PN}=O(v^{-1}).$ In particular, $G_{PP}$ and $G_{NN}$ are invertible.
      
  The center $Z_n$ is spanned by dual canonical basis of completely periodic type, define
  $$
    Z_n^\perp =\{h\in H: \langle h,z \rangle = 0, \quad \forall z\in Z\}
  $$
  so
  $$
    Z_n^\perp = \operatorname{span}_{\mathbb Q(v)}\{b_\alpha:\alpha \in N\}
  $$ 
  and $H = Z_n\oplus Z_n^\perp$. Projecting a completely periodic vector $b_\alpha$ onto $Z_n$ means substracting an appropriate combination of nonperiodic types. So $\operatorname{pr_{Z_n}}(b_\alpha) = b_\alpha-\sum_{i\in N} c_{i, \alpha}b_i$.

  To find $(c_{i,\alpha})$, because $\operatorname{pr_{Z_n}}(b_\alpha) \in Z_n$ and $b_a \in Z_n^\perp, a\in N$, so $\operatorname{pr_{Z_n}}(b_\alpha)$ is perpendicular to every $b_a, a\in N.$ Then
  \[
    0=\langle b_a,\operatorname{pr_{Z_n}}(b_\alpha)\rangle=\langle b_a, b_\alpha\rangle- \sum_{i\in N}c_{i,\alpha}\langle b_a, b_i\rangle, \quad a\in N
  \]
  So writing $C=(c_{i,\alpha})$, then $C=G_{NN}^{-1}G_{NP}$. Meanwhile,
  \begin{align*}
    \langle b_\alpha-\operatorname{pr_{Z_n}}(b_\alpha),\operatorname{pr_{Z_n}}(b_\beta) \rangle & = 0 \\
    \langle \operatorname{pr_{Z_n}}(b_\alpha),\operatorname{pr_{Z_n}}(b_\beta) \rangle & = \langle b_\alpha, \operatorname{pr_{Z_n}}(b_\beta) \rangle \\
     & = \langle b_\alpha, b_\beta-\sum_{i\in N}c_{i,\beta}b_i \rangle \\
     & = \langle b_\alpha, b_\beta\rangle - \sum_{i\in N}c_{i,\beta}\langle b_\alpha, b_i \rangle
  \end{align*}
  So if $G_P=\left(\langle \operatorname{pr_{Z_n}}(b_\alpha),\operatorname{pr_{Z_n}}(b_\beta)\rangle\right)$, then
  \[
    G_P = G_{PP} - G_{PN}C = G_{PP} - G_{PN}G^{-1}_{NN}G_{NP}
  \]
  Since $G_{PP} = I_P+O(v^{-1}), G_{NN}=I_N+O(v^{-1}), G_{NP}=O(v^{-1}), G_{PN}=O(v^{-1})$, so $G_P = I+O(v^{-1})$.
\end{proof}

We need the following lemma about general vectors and their Gram matrix.
\begin{Lem}\label{lem:z=p_k}
  Suppose $\{p_j\}$ are vectors with Gram matrix $(\langle p_i,p_j \rangle) = I+O(v^{-1})$, and $z=\sum_ja_j(v)p_j$ where each $a_j\in \mathbb Q[v,v^{-1}]$ satisfies $a_j(v)=a_j(v^{-1})$. If $\langle z,z \rangle = 1+O(v^{-1})$ and one coefficient $a_k$ is identically one, then $z=p_k$
\end{Lem}

\begin{proof}
  Let $d$ be the largest exponent occurring in any $a_j$. If $d>0$, the coefficient of $v^{2d}$ in $\langle z,z \rangle$ is the sum of the squares of the nonzero leading coefficients of those $a_j$ of degree $d$. This is positive, contraticting to $\langle z,z \rangle = 1+O(v^{-1})$, thus all $a_j$ have degree at most zero. Symmetry under $a_j(v)=a_j(v^{-1})$ makes them constants. Taking constant terms of the norm $\langle z,z \rangle$ gives $\sum_i a_i^2=1$. Because $a_k=1$, all other coefficients vanish.
\end{proof}

Let $A_r$ be the semisimple module with dimension $r\delta$. Then clearly 
$$ 
  A_r = \bigoplus_i S_i^{\oplus r}
$$ Suppose $E_r = q^{n {r \choose 2}}u_{A_r} = b_{(\ovr{1^r})}, E_0=1$. 
\begin{Prop}\label{prop: E_rande_r}
  For every $n\ge 1$ and $r\ge 0$, recall $\operatorname{pr_{Z_n}}: H_n\rightarrow Z_n$ and $\Phi_n:\Lambda\rightarrow Z_n$, then 
  \[
    \operatorname{pr_{Z_n}}(E_r) = \Phi_n(e_r)
  \]
\end{Prop}
\begin{proof}
  The monomials $x_\mu = \prod_jx_{\mu_j}=\Phi_n(c_\mu(t))$ form a basis of Z. Because the formula of $x_r$ \cite[Theorem 17]{Hubery2}, all summands of $x_r$ are soc-square-free, so among $x_1,x_2,\dots$, only $x_1$ contains semisimple summand and this summand, by $x_r$'s formula, is $(1-q^{-1})^nu_{A_1}$. A semisimple representation can only have semisimple subquotients. Consider $x_\mu = x_{\mu_1}\dots x_{\mu_L}$. Choose a basis element $u_{M_j}$ from summands of each $x_{\mu_j}$, then their product contributes to $u_{A_r}$ only if $A_r$ has a filtration with successive quotients $M_j$ corresponding to the order. $A_r$ is semismiple, hence $M_j$ is also semisimple. Since $\dim M_j=\mu_j\delta$, we have $M_j\cong A_{\mu_j}$. We just explained that if $x_r$ contains the semisimple term $u_{A_k}$, then $k=1$. So we have all quotients are $A_1$, where $\mu_j=1$ for all $j$. Since $|\mu|=r$, then $\mu = (1^r)$. Consequently, 
  $$
    [u_{A_r}]x_\mu=0, \quad \mu\neq (1^r)
  $$ 
  Finally, $E_r=q^{n{r\choose 2}}u_{A_r}$, and 
  \[
    \langle x_\mu, E_r \rangle = q^{n{r \choose 2}}([u_{A_r}]x_\mu)\langle u_{A_r}, u_{A_r}\rangle
  \]
  Therefore
  \[
    \langle x_\mu, E_r\rangle=0 \text{ if } \mu\neq (1^r)
  \]
  For $\mu=(1^r)$, recall 
  \[
    x_1 = (1-q^{-1})^nu_{A_1}+\text{ nonsemisimple terms}
  \]
  and $A_r$ is semisimple, so subquotients are also semismiple, thus nonsemisimple terms don't contribute to $u_{A_r}$. Therefore
  \[
    [u_{A_r}]x_1^r = (1-q^{-1})^{nr}[u_{A_r}]u_{A_1}^r
  \]
  The coefficient $[u_{A_r}]u_{A_1}^r$ is counting filtrations
  $$
    0 = F_1\subset F_1\subset\dots\subset F_r=A_r, \quad F_{i+1}/F_i = A_1
  $$
  At each vertex, this is a complete flag
  $$
    0\subset F_1(i)\subset\dots\subset F_r(i)=\mathbb F_q^r, \quad \dim F_j(i)=j
  $$
  For different $i$, these complete flags are independent of each other. The number of complete flags in $\mathbb F_q^r$ is 
  $$
   \prod_{i=1}^{r}\frac{q^i-1}{q-1} = [r]_q!
  $$
  And for $n$ vertices, there are $([r]_q!)^n$ many flags. There is no Hall twist because $\langle a\delta, b\delta \rangle = 0$. So
  $$
    [u_{A_r}]x_1^r = (1-q^{-1})^{nr}([r]_q!)^n
  $$
  We obtain 
  \[
    \langle x_1^r, E_r \rangle = (1-q^{-1})^{nr}([r]_q!)^nq^{n{r \choose 2}}\frac{q^{nr}}{|\GL_r(\mathbb F_q)|^n} = 1.
  \]

  On the symmetric function side, because $c_\mu$ is dual to $m_\mu$ and $e_r=m_{(1^r)}$. Hence $\langle x_\mu, \Phi_n(e_r)\rangle =\delta_{\mu,(1^r)}$. Nondegeneracy of Green's pairing proves the claim that 
  \[
    \operatorname{pr_{Z_n}}(E_r) = \Phi_n(e_r)
  \]
\end{proof}

Now we will prove conjecture 19. For $\lambda' = (a_1\ge \dots \ge a_L)$ put $M_\lambda = E_{a_L}\dots E_{a_1}, X_\lambda = M_{\ovr{\lambda}}$. The convolution diagrams gives the monomial triangularity 
\begin{equation}\label{eq:M_lambda}
  M_\lambda = \widetilde{u}_{X_\lambda}+\sum_{X<\ovr{\lambda}}c_{\lambda,X}(v)\widetilde{u}_X, \, c_{\lambda,X}(v)\in \mathbb Z[v,v^{-1}]
\end{equation}

\begin{Thm}
  For every $n\ge 1$ and every partition $\lambda$, the two identities of conjecture 19 hold.
\end{Thm}

\begin{proof}
   Use the elementary function expansion 
  \[
    s_\lambda = e_{\lambda'}+\sum_{\mu<\lambda}\beta_{\lambda\mu}e_{\mu'}, \quad \beta_{\lambda,\mu}\in \mathbb Z
  \]
  Define the bar-invariant integral Hall element with same coefficients $\beta_{\lambda\mu}$
  $$
    \omega_\lambda = M_\lambda + \sum_{\mu<\lambda}\beta_{\lambda\mu}M_\mu
  $$
  $\omega_\lambda$ expand in the canonical basis as :
  \[
    \omega_\lambda = \sum_\alpha A_\alpha(v)b_\alpha
  \]
  The coefficient $A_\alpha$ are Laurent polynomials with integer coefficients, they are bar invariant because $\omega_\lambda$ and $b_\lambda$ are bar invariant. Transition matrix between canonical and PBW basis are integral unitriangular. So $[b_{X_\lambda}]\tilde{u}_{Y}=0$ for $Y \prec X_{\lambda}$, and $\mu<\lambda$ implies $X_\mu\prec X_\lambda$. Therefore by definition \ref{eq:M_lambda}, $[b_{\ovr{\lambda}}]M_{\mu}=0$, so 
  \begin{equation} \label{eq:A_lambda(v)}
    A_{\ovr{\lambda}}(v) = [b_{\ovr{\lambda}}]M_\lambda+\sum_{\mu<\lambda}\beta_{\lambda\mu}[b_{\ovr{\lambda}}]M_{\mu}=1,
  \end{equation} 

  Because $M_\lambda = E_{a_L}\dots E_{a_1}$, combining proposition \ref{prop: E_rande_r}, we have 
  \begin{align*}
    \operatorname{pr_{Z_n}}(M_\lambda) & = \operatorname{pr_{Z_n}}(E_{a_L})\dots \operatorname{pr_{Z_n}}(E_{a_1}) \\
    & = \Phi_n(e_{a_L})\dots \Phi_n(e_{a_1})\\
    & = \Phi_n(e_{a_L}\dots e_{a_1})\\
    & = \Phi_n(e_{\lambda'})
  \end{align*}
  So 
  \begin{align*}
    \operatorname{pr_{Z_n}}(\omega_\lambda) & = \operatorname{pr_{Z_n}}(M_\lambda)+\sum_{\mu<\lambda}\beta_{\lambda\mu}\operatorname{pr_{Z_n}}(M_\mu) \\
    & = \Phi_n(e_{\lambda'})+\sum_{\mu<\lambda}\beta_{\lambda\mu}\Phi_n(e_{\mu'})\\
    & = \Phi_n(e_{\lambda'}+\sum_{\mu<\lambda}\beta_{\lambda\mu}e_{\mu'})\\
    & = \Phi_n(s_{\lambda})
  \end{align*}
  Center $Z_n = \bigoplus_{\lambda}\mathbb Q(v)b^\ast_{\ovr{\lambda}}$ is spanned by dual canonical basis of completely periodic type, $\operatorname{pr_{Z_n}}(\omega_\lambda)\in Z_n$ where $\omega_\lambda=\sum_\alpha A_\alpha(v)b_\alpha$. Recall $\operatorname{pr_{Z_n}}(b_{\ovr{\lambda}})$ in lemma \ref{lem:p_lambda}
  \[
    \operatorname{pr_{Z_n}}(\omega_\lambda) = \sum_{\mu\vdash |\lambda|} A_{\ovr{\mu}}\operatorname{pr_{Z_n}}(b_{\ovr{\mu}})
  \]
  So we have 
  \begin{equation}\label{eq:Phi_n(s_lambda)}
    \Phi_n(s_\lambda)=\sum_{\mu\vdash |\lambda|} A_{\ovr{\mu}}\operatorname{pr_{Z_n}}(b_{\ovr{\mu}})
  \end{equation}
  Because $\Phi_n$ preserving Green's pairing, 
  \begin{equation}\label{eq:normofPhi_n(S_lambda)}
    \langle \Phi_n(s_\lambda), \Phi_n(s_\lambda)\rangle = \langle s_\lambda, s_\lambda\rangle = 1+O(v^{-2n})
  \end{equation}
  The second equality because Schur functions are orthogonal at $v^{-2n}\rightarrow 0$. Now, apply equation \ref{eq:Phi_n(s_lambda)}, \ref{eq:A_lambda(v)}, \ref{eq:normofPhi_n(S_lambda)} to lemma \ref{lem:z=p_k}, we have proved our conjecture 19
  $$ \Phi_n(s_\lambda) = \operatorname{pr_{Z_n}}(b_{\ovr{\lambda}}).$$ 
\end{proof}

\section{A proof of conjecture 19 by Fock space}

In this section, we prove conjecture by representation theory method on Fock space. The majority methods were introduced in \cite{Schiffmann1}, \cite{Schiffmann2},\cite{VaragnoloVasserot} already.

We are working over $\mathbb Q(v)$, with conventions same as before. $|\mathbb F_q|=q=v^2, t=v^{-2n}, \eta=(-v)^{-(n-1)}.$ Write $\omega=v^{-1}$ for the quantum parameter used in the Fock space formula of \cite{Schiffmann1, LeclercThibon99}.

For a partition $\mu$, define 
$$
  R_n\mu=(\overbrace{\mu_1,\dots, \mu_1}^{n},\overbrace{\mu_2,\dots,\mu_2}^{n},\dots)
$$
$$
  D_n\mu=(n\mu_1,n\mu_2,\dots)
$$
They satisfy $(R_n\mu)'=D_n(\mu').$ 

We use Schiffmann's tensor and Fock actions after taking
vector-space duals at each vertex, without changing vertex labels.
Duality reverses the arrows and short exact sequences, matching
his submodule-first Hall product with our quotient-first convention.
With his parameter written as $\omega=v^{-1}$, his interval $[a,b]$
corresponds to our $I_{[a;b-a+1]}$, and our tensor vector $e_a$
corresponds to his $x_a$.
See \cite[Sections~1.1--1.4, 1.10, 3.1]{Schiffmann1}.

For a partition $\lambda$, the row interval
$[1-i,\lambda_i-i]$ in \cite[Section~3.1]{Schiffmann1}
has length $\lambda_i$. Its dual has socle at $1-i$.
Thus, in our socle-and-length notation, the corresponding row label is
\[
\kappa(\lambda) = \sum_i[1-i;\lambda_i], \quad i-\lambda_i\in \Z/n\Z
\]
Let $M_{\kappa(\lambda)}= \bigoplus_iI_{[1-i;\lambda_i]}, \, 1-i \in \Z/n\Z$. For $n$ consecutive rows of length $m$, $I_\lambda = \bigoplus_{i=1}^nI_{[i;m]},$ so $\kappa(R_n\lambda)=\ovr{\lambda}$. Schiffmann constructs a graded bialgebra isomorphism 
\[
  i: Z_n\rightarrow \Lambda_{\mathbb Q(v)}, \Psi=i^{-1}
\]
characterized by the action of the center on tensor and Fock spaces. \cite[Sections 2.2-2.3]{Schiffmann1}. His central elements are $\Phi(s_\lambda)$. Hubery's map is the pairing-preserving map $\Phi_n$, characterized by $\Phi(c_r(t))=x_r$. Define
$$
  \mathcal{A} = i\circ \Phi_n
$$

\subsection{The based quotient and extraction of a completely periodic coefficient}

Let $\mathcal F$ be the level-one Fock space with vacuum $\fock{0}$, standard basis $\fock{v}$, and canonical bases $\{G_\lambda^+\}$ and $\{G_\lambda^-\}$. Put 
$$
  \gamma:H_n\rightarrow \mathcal F, \, u\mapsto u\fock{0}
$$
Here $\mathcal F$ carries the transported Hall action. With our convention that $\kappa(\nu) \leftrightarrow \mathbf m(\nu)$, $\mathbf b_\nu^+ \leftrightarrow G_\nu^+$ and $\gamma(u) = u\fock{0}$, following \cite[Theorem 3.1]{Schiffmann1} that $\mathbf b_\nu\fock{0} = \mathbf b_\nu^+$, we have 
\begin{equation}\label{eq:gamma(b_k(v))}
  \gamma(b_{\kappa(\nu)}) = G_\nu^+
\end{equation}
the general theorem for higher-level is \cite[Section 4.2]{Schiffmann1}. This gives 
\begin{equation}\label{eq:gamma(b_M)}
  \gamma(b_M)\in \{G_\lambda^+:\lambda \text{ is a partition}\} \cup \{0\}.
\end{equation}
for every cyclic multisegment $M$.

For coefficient extraction, we also need to know that no other
canonical basis element has image $G_\nu^+$. Recall in \cite[Sections 12.2, 12.3]{VaragnoloVasserot}, there is an evaluation map $ev$
$$
  \operatorname{ev}: \mathbf U(\widehat{\mathfrak{sl}}_k)\rightarrow \mathbf U(\mathfrak{gl}_k)
$$
Evaluation map $\operatorname{ev}$ pulls the finite-type simple module $V_{\nu'}$ back to the
affine simple module $L_{\kappa(\nu)}$ with label $\kappa(\nu)$. Use $K$ denote Grothendieck group of corresponding category of representations. Then pullback induces 
\[
  E: K_{fin} \rightarrow K_{aff}, \quad [V_{\nu'}]\longmapsto [L_{\kappa(\nu)}]
\]
Its dual map is 
\[
  E^\vee: K_{aff}^\vee \rightarrow K^\vee_{fin} \quad E^\vee(f) = f\circ E
\]
For $[W]\in K_{aff}$, write $[W]=\sum_Mc_M[L_M]$, define $l_M([L_N])=\delta_{MN}$, then $l_M([W])=c_M$. Similarly define $l_\nu^{fin}([V_{\mu'}])=\delta_{\nu\mu}$. then
\begin{align*}
  E^\vee(l_M)([V_{\nu'}]) & = l_M(E([V_{\nu'}]))\\
                          & = l_M([L_{\kappa(\nu)}])\\
                          & = \delta_{M,\kappa(\nu)}
\end{align*} 
Consequently, we have that 
\[
  E^\vee(l_M) = 
   \begin{cases}
      l_\nu^{fin}, \quad & M=\kappa(\nu)\\
      0, \quad & \text{otherwise}
   \end{cases}
\]

The comparison diagram in
\cite[Section~12.3]{VaragnoloVasserot} identifies
$$
  l_M \leftrightarrow b_M(1), \quad l_\nu^{fin}\leftrightarrow G_\nu^+(1), \quad E^\vee \leftrightarrow \gamma_1
$$
Because $G_{\nu}^+(v) = \fock{v}+\sum_{\mu,\nu}a_{\mu,\nu}(v)\fock{\mu}$, so $G_{\nu}^+(1)$ is not zero. 
Therefore, 
\[
  \gamma_1(b_M(1)) = 
    \begin{cases}
      G_\nu^+(1), \quad & M=\kappa(\nu)\\
      0, \quad & \text{otherwise}
    \end{cases}
\]

The above prove for $\gamma_1$ case, we want to prove in general that $\gamma(b_M)=0$ where $M\neq \kappa(\nu)$, any $\nu$. Because by \ref{eq:gamma(b_k(v))} and \ref{eq:gamma(b_M)} we have that $\gamma(b_M)= 0$ or $G_\mu^+$, suppose $\gamma(b_M)=G_\nu^+$ for some $\nu$, then the $\gamma_1$ case gives that
\[
  \gamma_1(b_M(1)) = G_\nu^+(1)
\]
But since $M\neq \kappa(\nu)$, any $\nu$, so $\gamma_1(b_M(1))=0$, then $G_\nu^+(1)=0$. Because $G_v^+$ are canonical basis, they cannot be $0$ for nonzero $\nu$, therefore a contradiction. So $\gamma(b_M)=0$ for $M\neq \kappa(\nu)$. So we obtain the following conclusion:
\begin{equation}\label{eq:gamma(basis)}
  \gamma(b_M) = 
    \begin{cases}
        G_\nu^+, \quad & M=\kappa(\nu)\\
        0, \quad & \text{otherwise}
    \end{cases}
  \end{equation}
So $b_M$ under $\gamma$ corresponds to $0$ or canonical basis $G_\nu^+$.

If $[b_M]z$ denotes the coefficient in the Hall canonical expansion, due to \ref{eq:gamma(basis)} and $\kappa(R_n\nu)=\ovr{\nu}$, we have that 
\begin{equation}
  [b_{\ovr{\nu}}]z = [G_{R_n\nu}^+]\gamma(z)
\end{equation}

\subsection{Change of symmetric-function coordinates}
Both $i$ and $\Phi_n$ are graded Hopf isomorphisms after extending scalars. Primitive subspace of symmetric functions in degree $r$ is spanned by $p_r$, there is a scalar $\alpha_r$ such that $\mathcal A(p_r)=\alpha_rp_r$. In the following, we will determine $\alpha_r$ using the rank-one tensor representation.

Recall $i:Z\rightarrow \Lambda$, an isomorphism from the center of Hall algebra to ring of symmetric functions. Define 
$$
\operatorname{ev}_1(f)=f(y,0,\dots), \quad i_1=\operatorname{ev}_1\circ i:Z_n\rightarrow \mathbb Q(v)[y]
$$
Thus
\[
  i_1(\Phi_n(p_r)) = \operatorname{ev}_1(\mathcal A(p_r)) = \alpha_ry^r
\]
since $\operatorname{ev}_1(p_r) = y^r$.

Let $\mathcal V=\oplus_{a\in \Z}\Q(v)e_a$. Because our arrows in quiver is $i\rightarrow i-1$, under the duality convention fixed above, $e_a$ corresponds to
Schiffmann's $x_a$. We write the Hall algebra action on the left, as $he_a$. Equation (1.3) \cite[equation 1.3]{Schiffmann1} reads that for a nonzero module $M$, 
\begin{equation}\label{eq:fock-tensor-action}
 \widetilde u_M e_a=
 \begin{cases}
  e_{a+\ell},&M\cong I_{[a;\ell]}\text{ for some }\ell\geq1,\\
  0,&\text{otherwise}.
 \end{cases}
\end{equation}
The unit acts as identity. Therefore a nonzero action comes from an interval module with socle vertex at $i$. Decomposable module acting as $0$. The one-variable operator $y$ is the shift
\[
  e_ay = e_{a+n}, \quad e_ay^r = e_{a+nr}
\]
This is the action of $X_1^{-1}$ in \cite[equation (1.6)]{Schiffmann1}. A central element $h$ acts by this polynomial in the shift:
\[
  he_a = e_ai_1(h)
\]
Suppose $h \in Z_n$ is homogeneous of dimension $r\delta$, with $r>0$ and fix $a$. Such a module has total dimension $nr$. An indecomposable interval module of that dimension has length $nr$. So the only PBW term of $h$ that can contribute on $e_a$ is $I_{[a;nr]}$, and $\tilde{u}_{I_{[a;nr]}}e_a=e_{a+nr}=e_ay^r$. Consequently,
\[
  i_1(h) = ([\tilde{u}_{I_{[a;nr]}}]h)y^r
\] 
Centrality makes this expression independent of the chosen $a$. For this module, $\dim\End(I_{[a;nr]})=r, \Aut(I_{[a;nr]})(q)=q^r(1-q^{-1}), \tilde{u}_{I_{[a;nr]}}=v^{-(n-1)r}u_{I_{[a;nr]}}$. Hubery's explicit formula for $x_r$ gives 
\[
  [\tilde{u}_{I_{[a;nr]}}]x_r = (-1)^{(n+1)r}v^{-(n-1)r}(1-v^{-2})=\eta^r(1-v^{-2})
\]
Consequently, for $C(z) = 1+\sum_{r\ge 1}x_rz^r$,
\begin{align*} \label{eq:C(z)1}
  i_1(C) & = 1+(1-v^{-2})\sum_{r\ge 1}(\eta yz)^r = \frac{1-v^{-2}\eta yz}{1-\eta yz}\\
  \operatorname{log}i_1(C(z)) & = \operatorname{log}(1-v^{-2}\eta yz) - \operatorname{log}(1-\eta yz) \\
  & = -\sum_{r\ge 1}\frac{(v^{-2}\eta yz)^r}{r} + \sum_{r\ge 1}\frac{(\eta yz)^r}{r}\\
  & = \sum_{r\ge 1}\frac{(1-v^{-2r})(\eta yz)^r}{r}\\
  & = \sum_{r\ge 1}\frac{\eta^r(1-v^{-2r})}{r}y^rz^r
\end{align*}
On the other hand, the generating series of the cyclic symmetric functions is 
\begin{align*}
  C(z) & = \operatorname{exp}(\sum_{r\ge 1}\frac{1-v^{-2nr}}{r}\Phi_n(p_r)z^r)\\
  \operatorname{log}i_1(C(z)) & = \sum_{r\ge 1}\frac{1-v^{-2nr}}{r}i_1(\Phi_n(p_r))z^r\\
  & = \sum_{r\ge 1}\frac{1-v^{-2nr}}{r}\alpha_ry^rz^r
\end{align*}
Comparing coefficients of $y^rz^r$ determines $\alpha_r$ and yields that 
\[
  \alpha_r = \frac{\eta^r(1-v^{-2r})}{1-v^{-2nr}}
\]
and
\[
  \mathcal A(p_r)= \eta^r\frac{1-v^{-2r}}{1-v^{-2nr}}\,p_r 
\]

\subsection{The Fock dual vector for a completely periodic type}
Equip $\mathcal F$ with the bilinear form 
$$
  (\fock{\nu},\fock{\tau})_\mathcal F = \delta_{\nu\tau},
$$
and write $(G_\nu^+)^\vee$ for $G_\nu^+$ dual canonical vector. This is a Fock-space dual, different from Hall algebra's Green-pairing.

Let $\tilde{S}_\mu$ denote the operator on Fock space corresponding to the ordinary Schur function $s_\mu$. By \cite[equation 94]{LeclercThibon99}, we have 
$$
  G_{D_n\mu}^- = \tilde{S}_\mu\fock{0}
$$
Recall $i:Z_n\rightarrow \Lambda, \, \Psi=i^{-1}$ were chosen so central elements $z$ and symmetric functions $i(z)$ induces same Fock-space operator. Then taken $z=\Psi(s_\mu)$, we have $i(z)=s_\mu$, so 
$$
 \Psi(s_\mu)\fock{0}=\tilde{S}_\mu\fock{0}
$$
Meanwhile, 
\begin{equation}\label{eq:schur-action}
  \gamma(\Psi(s_\mu))=\Psi(s_\mu)\fock{0}=\tilde{S}_\mu\fock{0}=G_{D_n\mu}^-
\end{equation}

Define a prime on Fock space as a semilinear involution sending $\fock{v}$ to $\fock{v'}$ and $\omega$ to $\omega^{-1}$. As stated in \cite[Theorem 7.13, 7.14]{LeclercThibon99}, in our conventions:
$$ 
  ((G_\nu^+)^\vee)' = G_{\nu'}^-, \quad (G_{D_n\tau}^-)' = (-\omega)^{(n-1)|\tau|}G_{D_n(\tau')}^-
$$

\begin{Lem}
  For $d=|\mu|$, we can identify $(G^+_{R_n\mu})^\vee$ with $\eta^d\gamma(\Psi(s_\mu))$.
\end{Lem}
\begin{proof}
   \begin{align*}
      (G^+_{R_n\mu})^\vee & = (G^-_{D_n(\mu')})' \\
                          & = (-\omega)^{(n-1)d}G^-_{D_n\mu}\\
                          & = \eta^d\gamma(\Psi(s_\mu))
   \end{align*}
\end{proof}
\subsection{The Heisenberg pairing and the cancellation}
\begin{Lem}
Pull back the Fock pairing along the central map by setting
\[
  (f,g)_F = (\gamma(\Psi(f)), \gamma(\Psi(g)))_{\mathcal F}.
\]
The Heisenberg commutator and adjointness formulas give 
\[
  (p_\rho, p_\sigma)_F = \delta_{\rho\sigma}z_\rho\prod_j\frac{1-v^{2n\rho_j}}{1-v^{2\rho_j}}.
\]
\end{Lem}
\begin{proof}
Indeed, $\phi(f)=\gamma(\Psi(f))=\Psi(f)|0\rangle$, under this map $\phi(p_rf)=B_{-r}\phi(f)$, in particular $\phi(p_r)=B_{-r}\fock{0}$, so $p_r$ acting as the creation operator $B_{-r}$, its adjoint is $B_r$, the vacuum has norm $1$ and is killed by $B_r$ for $r> 0$ and 
\[
  [B_r, B_{-s}] = \delta_{rs}r\frac{1-\omega^{-2nr}}{1-\omega^{-2r}}  
\] which is \cite[equation 80]{LeclercThibon99}. Repeated commutator relation gives the factors 
\begin{align*}
  B_rB_{-r}^m & = B_{-r}^mB_r + mr\frac{1-\omega^{-2nr}}{1-\omega^{-2r}}B_{-r}^{m-1}\\
              & = B_{-r}^mB_r + mrK_rB_{-r}^{m-1}, \quad K_r = \frac{1-\omega^{-2nr}}{1-\omega^{-2r}}
\end{align*}
Consequently, 
\begin{align*}
  B_rB_{-r}^m\fock{0} = mrK_rB_{-r}^{m-1}\fock{0}
\end{align*} 
Now apply $B_r$ to $B_rB_{-r}^m\fock{0}$ will give $mrK_r(m-1)rK_rB_{-r}^{m-2}\fock{0}$, so inductively we have 
\[
  B_r^mB_{-r}^m\fock{0} = m!r^mK_r^m\fock{0}.
\]
So by adjointness and norm of vacuum
\begin{align*}
  (p_r^m,p_r^m)_F = (\fock{0}, B_r^mB_{-r}^m\fock{0})_\mathcal F = m!r^mK_r^m
\end{align*}
So for general $p_\rho = \prod_rp_r^{m_r}$, we have 
\begin{align*}
  (p_\rho,p_\sigma)_F = \delta_{\rho,\sigma}\prod_{r\ge 1}m_r!r^{m_r}K_r^{m_r}
\end{align*}
\end{proof}

Write $(,)_0$ for the Hall inner product on symmetric functions, so $(p_\rho,p_\sigma)_0=\delta_{\rho\sigma}z_\rho$, and the Schur functions are orthogonal. Put
\begin{align*}
   R_r=\frac{1-v^{-2nr}}{1-v^{-2r}}
\end{align*}
The power-map equation says 
$$
  \mathcal A(p_r) = \frac{\eta^r}{R_r}p_r,
$$
The Heisenberg-pairing equation says 
$$
  (p_r,p_r)_F = rK_r
$$
We have that $K_r = \frac{-v^{2nr}(1-v^{-2nr})}{-v^{2r}(1-v^{-2r})}=v^{2(n-1)r}R_r$, so
\begin{align*}
  \eta^r(\mathcal A(p_r),p_r)_F & = \eta^r(\frac{\eta^r}{R_r})(p_r,p_r)_F\\
                                & = r \eta^r(\frac{\eta^r}{R_r})K_r\\
                                & = rv^{2(n-1)r}\eta^{2r} 
\end{align*}
Because $\eta = (-v)^{-(n-1)}$, $\eta^{2r} = v^{-2(n-1)r}$. Hence 
\[
  \eta^r\frac{\eta^r}{R_r}K_r = v^{-2(n-1)r}v^{2(n-1)r}=1
\]
Therefore
$$
\eta^r(\mathcal A(p_r),p_r)_F = r = (p_r,p_r)_0
$$
So the correct Fock pairing gives exactly the Hall inner product. Because $p_\rho = \prod_jp_{\rho_j}$, multiplying over parts of a partition, using bilinearity, proves that for homogeneous $f,g$ of degree $d$,
$$
  \eta^d(\mathcal Af,g)_F = (f,g)_0
$$

\subsection{Proof of conjecture 19}
\begin{Thm}
  The based quotient, the Schur-action, duality identities, pairing calculations above imply
 \[
   \Phi_n(s_\lambda) = \operatorname{pr_{Z_n}}(b_{\ovr{\lambda}}), \quad \Phi_n(S_\lambda(t)) = b_{\ovr{\lambda}}^\ast
 \]
\end{Thm}
\begin{proof}
  Let $|\lambda|=|\mu|=d$. Since $\Phi_n=\Psi\mathcal A,$ coefficient extraction and Fock duality give
  \begin{align*}
    [b_{\ovr{\mu}}]\Phi_n(s_\lambda) & = [G_{R_n\mu}^+]\gamma(\Phi_n(s_\lambda))\\
    & = (\gamma(\Phi_n(s_\lambda)), (G_{R_n\mu}^+)^\vee)_{\mathcal F}\\
    & = \eta^d(\mathcal As_\lambda, s_\mu)_{F}\\
    & = (s_\lambda, s_\mu)_0\\
    & = \delta_{\lambda,\mu}
  \end{align*}
 Thus all completely periodic coefficients in the canonical expansion of $\Phi_n(s_\lambda)$ vanish except its coefficient, which is $1$, at $b_{\ovr{\lambda}}$. By \cite[Theorem 18]{Hubery2}, \cite[section 2.4]{Schiffmann1}, there are only completely periodic dual canonical basis elements in center of Hall algebra, so projection kills all non-completely-periodic canonical basis elements. Since $\Phi_n(s_\lambda)$ is central, projecting its expansion yields 
 \[
   \Phi_n(s_\lambda) = \operatorname{pr}_{Z_n}(b_{\ovr{\lambda}}).
 \]
 By duality, we have the other half
 \[
   b^\ast_{\ovr{\lambda}} = \Phi_n(S_\lambda(t)).
 \] 
\end{proof}


\begin{thebibliography}{99}
\bibitem{Ringel} Ringel, C.M. "Hall algebras and quantum groups." Invent Math 101 (1990): 583-591. https://doi.org/10.1007/BF01231516
\bibitem{Lusztig1} Lusztig, G. “Quivers, Perverse Sheaves, and Quantized Enveloping Algebras.” Journal of the American Mathematical Society 4, no. 2 (1991): 365-421. https://doi.org/10.2307/2939279.
\bibitem{Lusztig2} Lusztig, George. "Green polynomials and singularities of unipotent classes." Advances in Mathematics 42, no. 2 (1981): 169-178.
\bibitem{Lusztig3}Lusztig, George, "Canonical bases arising from quantized enveloping algebras." Journal of the American Mathematical Society, volume 3, no.2, 1990: 447--498
\bibitem{Schiffmann1} O. Schiffmann, "The Hall algebra of a cyclic quiver and canonical bases of Fock spaces." International Mathematics Research Notices, vol. 2000, no. 8: 413-440. https://doi.org/10.1155/S1073792800000234.
\bibitem{Schiffmann2} Schiffmann, Olivier. "Quivers of type A, flag varieties and representation theory." arXiv preprint math/0301128 (2003).
\bibitem{Schiffmann3} Schiffmann, Olivier. "Lectures on Hall algebras" arXiv preprint https://arxiv.org/abs/math/0611617 (2009)
\bibitem{Schiffmann4} Schiffmann, Olivier. "Lectures on canonical and crystal bases of Hall algebras" arXiv preprint https://arxiv.org/abs/0910.4460 
\bibitem{Hubery1} Hubery, Andrew. "Symmetric functions and the centre of the Ringel-Hall algebra of a cyclic quiver." Mathematische Zeitschrift 251, no. 3 (2005): 705-719.
\bibitem{Hubery2} Hubery, Andrew. "Ringel-Hall algebras of cyclic quivers." arXiv preprint arXiv:0904.0180 (2009).
\bibitem{B} Bongartz, Klaus. "Degenerations for representations of tame quivers". Annales scientifiques de l'École Normale Supérieure, Serie 4, Volume 28 (1995) no. 5, pp. 647-668. doi: 10.24033/asens.1728
\bibitem{Z} G.~Zwara, "Degenerations of finite-dimensional modules are given by
extensions", Compositio Math.\ 121 (2000), no.~2, 205--218.
\bibitem{R} C.~Riedtmann, \emph{Degenerations for representations of quivers with
relations}, Ann.\ Sci.\ \'Ecole Norm.\ Sup.\ 19 (1986), 275--301.
\bibitem{He} A.~Henderson, "Nilpotent orbits of linear and cyclic quivers and
Kazhdan--Lusztig polynomials of type A", Represent.\ Theory 11 (2007), 95--121.
\bibitem{BBD}
A.~A.~Beilinson, J.~Bernstein, and P.~Deligne, \emph{Faisceaux
pervers}, Ast\'erisque \textbf{100}, Soci\'et\'e Math\'ematique
de France, 1982.
\bibitem{Sauter} Julia Sauter, "Cell decompositions of quiver flag varieties for nilpotent representations of the oriented cycle". arXiv preprint https://arxiv.org/abs/1509.08026
\bibitem{Eberhardt} Jens Niklas Eberhardt, Catharina Stroppel, "Motivic Springer theory",Indagationes Mathematicae,Volume 33, Issue 1,
(2022): 190-217, https://doi.org/10.1016/j.indag.2021.11.004.
\bibitem{Precup} Precup, M., Tymoczko, J. Hessenberg varieties of parabolic type. Geom Dedicata 214, 519–542 (2021). https://doi.org/10.1007/s10711-021-00626-x
\bibitem{deCataldo}
M.~A.~de Cataldo, \emph{Perverse sheaves and the topology of algebraic varieties}, in \emph{Geometry of Moduli Spaces and Representation Theory}, IAS/Park City Mathematics Series \textbf{24}, American Mathematical Society, 2017, 1--58.
\href{https://www.math.stonybrook.edu/~mde/MyPublishedPapers/PCMI_2015_Lecture_Notes.pdf}{Author's lecture notes}.
\bibitem{Juteau}
Daniel Juteau, "Modular Springer correspondence, decomposition matrices and basic sets". arXiv preprint https://arxiv.org/abs/1410.1471
\bibitem{LeclercThibon99}
B.~Leclerc and J.-Y.~Thibon,
\emph{Littlewood--Richardson coefficients and Kazhdan--Lusztig
polynomials},
\href{https://arxiv.org/abs/math/9809122}{arXiv:math/9809122},
version~3 (1999).
\bibitem{VaragnoloVasserot}
M.~Varagnolo and E.~Vasserot,
\emph{On the decomposition matrices of the quantized Schur algebra},
\href{https://arxiv.org/abs/math/9803023}{arXiv:math/9803023},
version~3 (1999).
In particular, Sections~12.2--12.3 and the evaluation diagram.

\end{thebibliography}
\end{document}